\documentclass[a4paper,fleqn]{cas-sc}

\usepackage[numbers,sort&compress]{natbib}
\usepackage[utf8]{inputenc} % For accents é, ö, etc.
\usepackage{accents}				% For custom arrows on math
\usepackage{todonotes}
\usepackage{subcaption}
\usepackage{stmaryrd} % Brackets for v_jump
\usepackage{amsthm} % For theorems
\usepackage[makeroom]{cancel} % To cancel terms in eqs
\usepackage{bookmark} % To add bookmarks in pdf
\usepackage{empheq}
\usepackage{ulem}

\usepackage{tikz}
\usetikzlibrary{decorations.markings,decorations.pathreplacing,calc,shapes,arrows}
\usepackage{pgfplotstable}
\usepackage{pgfplots}
\pgfplotsset{compat=1.17}
\newcommand{\norm}[1]{\left\lVert#1\right\rVert}
\newcommand{\mat}[1]{\underline{\mathbf{#1}}}
\newcommand\acclrvec[1]{\accentset{\,\leftrightarrow}{#1}}	% define
\newcommand{\blocktensor}[1]{\acclrvec{{\mathbf #1}}}	
\def\d{\mathrm{d}}
\newcommand{\bigpartialderiv}[2]{ \frac{\partial {#1}}{\partial {#2} } }

\newcommand\stateG[1]{\boldsymbol #1}

\newcommand\state[1]{\mathbf{#1}}
\newcommand{\CG}{{\mathrm{CG}}}
\newcommand{\FV}{{\mathrm{FV}}}

\newtheorem{proposition}{Proposition}

\newtheorem{remark}{Remark}

\begin{document}

\let\WriteBookmarks\relax
\def\floatpagepagefraction{1}
\def\textpagefraction{.001}

\shorttitle{Subcell limiting strategies for LGL-CGSEM}
\shortauthors{McDonnell et al.}
%\begin{frontmatter}

\title [mode = title]{Subcell limiting strategies for Legendre-Gauss-Lobatto continuous Galerkin spectral element methods}

\author[1]{Cian McDonnell}[type=editor,
                        auid=000,bioid=1,orcid=0009-0000-6220-957X]
\cormark[1]
\ead{cian.mcdonnell@upm.es}

\credit{Methodology, Software, Validation, Formal Analysis, Data Curation, Writing, Visualization}

\author[1]{Andrés M. Rueda-Ramírez}[type=editor,
                        auid=000,bioid=1,
orcid=0000-0001-6557-9162]
%\ead{am.rueda@upm.es}

\credit{Conceptualization, Methodology, Software, Validation, Formal Analysis, Data Curation, Writing, Visualization}

\author[2]{Oriol Lehmkuhl}
[orcid=0000-0002-2670-1871]
\credit{Conceptualization, Methodology, Validation, Formal analysis, Data Curation, Writing - Original Draft}

\author[2]{Jordi Muela}
[orcid=0000-0003-1583-8490]
\credit{Conceptualization, Methodology, Validation}

\author[2]{José M. Cela-Paris}
[orcid=0009-0001-2971-2146]
\credit{Methodology, Software}

\author[1]{Eusebio Valero}
[orcid=0000-0002-1627-6883]
\credit{Validation, Writing - Original Draft}

\address[1]{School of Aerospace Engineering (ETSIAE), Universidad Politécnica de Madrid, Madrid, Spain}

\address[2]{Barcelona Supercomputing Center, Barcelona, Spain}


\begin{abstract}
In this paper, we implement a subcell limiting method for systems of equations of gas dynamics using continuous Galerkin spectral element methods (CGSEM) with collocated Legendre-Gauss-Lobatto (LGL) quadrature.
The method, similar to those that have previously been developed for discontinuous Galerkin spectral element methods (DGSEM), blends the convective term of the high-order CGSEM method with a compatible low-order finite volume discretization at the node (subcell) level, while retaining the local conservation properties of the scheme. 
Using the summation-by-parts property of the continuous Galerkin operators, we rewrite the spatial discretization operator, and a high-order stabilization term based on local projection stabilization (LPS), as flux-differencing formulae. This allows a straightforward blending of the high- and low-order schemes.
Depending on the desired outcome, different blending strategies can be employed to heuristically improve the quality of the solution, or provably make the method preserve certain bounds. 
In particular, we use monolithic convex limiting (MCL) techniques to impose physical (positivity of density and pressure) and numerical admissibility bounds. 
The method is locally conservative and can handle strong gradients and unphysical oscillations in the solution. We present the method in several cases, with features that are problematic to capture using the standard CGSEM, such as strong shock waves and under-resolved structures. The method is implemented within SOD2D, a GPU-accelerated CGSEM solver.
\end{abstract}

%\includegraphics{figs/grabs.pdf}

\begin{keywords}
Flux-Differencing, Continuous Galerkin, Spectral Element Methods,
Subcell Limiting, Bounds Preserving
\sep 
\end{keywords}

\maketitle

\section{Introduction}
\label{sec:Introduction}

% Problems high order
High-order schemes can produce nonphysical oscillations in the presence of discontinuities of the solution, e.g., shocks.
Due to ringing artifacts that occur when high gradients or discontinuities are approximated by piecewise-polynomial bases, shocks can lead to nonphysical negative values of some solution quantities \cite{Rueda-Ramirez2020}, such as density or pressure. Under-resolved features can also cause instability due to aliasing \cite{Gassner2013Turbulence}.
To deal with these issues, several stabilization techniques have been developed based on artificial viscosity \cite{hiltebrand2014entropy,Persson2006,Klockner2011}. More recent works use combinations of the high-order scheme with a more robust low-order scheme, e.g.  \cite{Vilar2019,Sonntag2017,Hennemann2020,Rueda-Ramirez2020,Rueda-Ramirez2021,kuzmin2020monolithic,kuzmin2010failsafe,hajduk2021monolithic,guermond2019invariant}. Such hybrid schemes have been used to discretize general non-conservative systems of balance laws \cite{Rueda-Ramirez2020}, as they are able to handle strong shocks efficiently \cite{RUEDARAMIREZ2022}, and can be used to impose bounds on physical quantities.
Certain hybrid schemes, such as \cite{Rueda-Ramirez2021,Pazner2020}, work by applying the theory of summation-by-parts (SBP) operators to the discontinuous Galerkin spectral element method, or DGSEM. An operator $\mat{Q} \in \mathbb{R}^{N+1,N+1}$ on a spectral element with $N+1$ nodes is defined as an SBP operator if it fulfils the property
\begin{equation} \label{eq:SBP_property}
    \mat{Q} + \mat{Q}^T = \mat{B},
 \end{equation}
where $\mat{B} \coloneqq \mathrm{diag} ([-1, 0, \ldots, 0, 1]) \in \mathbb{R}^{N+1,N+1}$ is the so-called boundary evaluation matrix.
\citet{Gassner2013} showed that the DGSEM \cite{black1999conservative,kopriva2009implementing} that uses Legendre-Gauss-Lobatto (LGL) points is an SBP operator with a diagonal norm.
This equivalence allowed an application of the stability theory of SBP operators to the DGSEM framework.
Fisher and Carpenter showed in \cite{Fisher2013a,Carpenter2014} that diagonal norm SBP discretizations can be written as a finite-volume type formula. Local entropy conservation/dissipation can also be guaranteed with the right choice of numerical volume fluxes.

% Use for blending
Recent works \cite{Hennemann2020,RUEDARAMIREZ2022} have exploited the fact that the flux-differencing formula of \citet{Fisher2013a} is not only useful to show local conservation, but can also be used to construct bounds-preserving methods using subcell-wise limiting (as in, e.g. \cite{Pazner2020}).
As opposed to the element-wise limiting technique \cite{Rueda-Ramirez2021,Rueda-Ramirez2020}, the subcell-wise limiting technique computes node-local convex combinations of the high- and low-order operators, leading to a very local addition of dissipation.

When limiting of the high-order solution is considered at the subcell level, the continuous Galerkin spectral element method (CGSEM), in which continuity of the solution is imposed at every node, presents several potential advantages over DGSEM. Firstly, continuity of the solution at the element boundaries increases the minimum size of subcell used in the low-order method. This imposes a less strict requirement on the timestep. In DGSEM, collocated nodes belonging to different elements have different values of the solution and hence cannot be treated as a single subcell. Secondly, continuity ensures that each node is located nearer to the center of its subcell in CGSEM. In contrast, DGSEM forces nodes at element boundaries to be located at a face of their subcell, causing significant mesh imprinting, especially at lower polynomial orders.

We show that the techniques applied to DGSEM in \cite{Pazner2020,RUEDARAMIREZ2022} can also be used to write the continuous Galerkin spectral element method (CGSEM) with LGL quadrature as a flux-differencing formula. We use split-forms of the CGSEM based on two-point fluxes to improve robustness. These can be used to ensure the high-order scheme fulfils certain desirable properties, such as kinetic energy preservation (KEP) or entropy conservation (EC) \cite{Hicken2019}.
To take advantage of the aforementioned subcell-level properties, we blend the CGSEM with a low-order finite-volume (FV) method using subcell limiting and apply the techniques in a variety of challenging cases. Despite the need for continuity at every point of the solution in continuous Galerkin, we see that the hybrid method is effective at removing ringing artifacts, while preserving strong gradients and small-scale features that naturally arise in the cases. 
The amount of low-order method added in these hybrid discretizations can be selected according to several approaches. Heuristic indicators may be used, or alternatively, bounds-preserving methods. These include monolithic convex limiting (MCL) \cite{kuzmin2020monolithic,rueda2023monolithic} or flux-corrected transport (FCT) schemes \cite{KuzminLohnerTurekFCT,LOHMANN2017}. Both methods have been used to construct schemes which preserve certain properties of the solution throughout the entire domain, such as positivity of density and pressure, or entropy conservation. By limiting the advective term of the conservation law, we implement schemes that preserve positivity of density and pressure in the case of the compressible Euler equations.

Additionally, we implement a numerical diffusion term in the form of local projection stabilization (LPS) to remove high-spatial-frequency components of unphysical oscillations, as in \cite{Kuzmin2020entropyconserve} and \cite{Hicken2019}. By writing the LPS operator as its own flux-differencing formula and adding it to the standard high-order flux before any limiting is carried out, this is implemented while preserving the desired positivity and/or numerical admissibility bounds guaranteed by the limiters  in the compressible Euler equations. \\

The remainder of this paper is organised as follows: Section \ref{sec:Numerics} discusses the construction of the flux differencing formulae, limiting techniques used, and the implementation of the method in SOD2D, a Fortran-based CFD solver. Section \ref{sec:Results} shows  the results of the method in several cases, with different limiters used, as well as measurements of the method's convergence behavior. The results are compared to existing literature where possible. Section \ref{sec:Conclusions} draws conclusions and summarises the major contributions made by the work. Finally, Appendix \ref{app:3D} describes certain details of extending the method to multiple dimensions.

\section{Numerical Methods} \label{sec:Numerics}

We consider general nonlinear systems of conservation laws of the form
\begin{equation} \label{eq:conservation-law}
\bigpartialderiv{}{t} \state{u} 
+ \bigpartialderiv{}{x} \blocktensor{f}^a (\state{u}) -\bigpartialderiv{}{x} \blocktensor{f}^{\nu} (\state{u},\state{\nabla u}) 
= \state{0},
\end{equation}
where 
$\state{u}$ is a state vector, $\blocktensor{f}^a$ is a possibly nonlinear advective flux function, and $\blocktensor{f}^{\nu}$ is a viscous flux function.
Many systems of equations can be written in this form, including the compressible Navier Stokes equations (with no source term) and compressible Euler equations.

In this paper, we only limit the advective flux, as the instabilities introduced in high-order methods are most prominent in cases where advection dominates. This is discussed in, for example, \cite{ BurmanHansboStabilization,JohnKnobloch2007}. In the sections that follow, we will therefore split the time derivative into advective and viscous parts:

\begin{align}
    \bigpartialderiv{}{t} \state{u} 
- \mathrm{T}_{a} \state{u} &-\mathrm{T}_{\nu} \state{u}
= \state{0} \\
\label{eq:conservation-advective-term}
\mathrm{T}_a \state{u}
&+ \bigpartialderiv{}{x} \blocktensor{f}^a (\state{u})= \state{0} \\
\mathrm{T}_{\nu}\state{u}
&- \bigpartialderiv{}{x} \blocktensor{f}^{\nu} (\state{u},\state{\nabla u}) = \state{0}
\end{align}
This limiting of only the advective flux has previously been carried out in \cite{RuedaRamirezMHD}.

For compactness and readability, in this section, we present numerical discretization schemes for the one-dimensional conservative system of conservation laws \eqref{eq:conservation-law}. 
The schemes for three-dimensional conservative systems on general curvilinear meshes can be obtained using tensor-product expansions and are summarized for completeness in Appendix \ref{app:3D}.

\subsection{High-Order CGSEM Discretization}
\label{sec:CGSEMDisc}
To approximate the solution of \eqref{eq:conservation-law}, we tessellate the domain into non-overlapping elements and impose continuity of the solution across element interfaces. To make the mass matrix $\mat{M}$ diagonal and take advantage of the results of \cite{Gassner2013}, we use Legendre-Gauss-Lobatto quadrature and use discretization nodes that are collocated with the necessary quadrature nodes. This choice also makes it more straightforward to impose continuity between elements, as collocating with the LGL quadrature requires a node to be located at each boundary between elements. The degrees of freedom at this node receive contributions from each parent element. Thus, the CGSEM semi-discretization of the \textbf{advective term} \eqref{eq:conservation-advective-term} for the node $j \in [0,N]$ of element $e$ \textbf{in strong form} reads 
\begin{empheq}{align} \label{eq:CGSEM} %[box=\fbox]
\big(J^e \omega_j + \delta_{0j} J^{e-1} \omega_N &+ \delta_{Nj} J^{e+1} \omega_0 \big) \dot{\state{u}}^{a,e}_j 
\nonumber
\\
&+
\underbrace{
2\sum_{k=0}^N Q_{jk} \left( \state{f}^{e,*}_{(j,k)} \right)
}_{\mathrm{Volume \, term}}
+
2\delta_{0j}
\underbrace{
\sum_{k=0}^N Q_{Nk} \left( \state{f}^{e-1,*}_{(N,k)} \right)
}_{\mathrm{Left-element \, term}}
+
2\delta_{Nj}
\underbrace{
\sum_{k=0}^N Q_{0k} \left( \state{f}^{e+1,*}_{(0,k)} \right)
}_{\mathrm{Right-element \, term}}
= \state{0},
\end{empheq}
where $J$ is the mapping Jacobian determinant, $\omega_j$ is the quadrature weight of node $j$, and $\delta_{ij}$ denotes Kronecker's delta function with node indices $i$ and $j$. $\dot{\state{u}}^{a,e}_{j}$ is the approximation to the time derivative due to the advective term, $\mathrm{T}_a \state{u}$ at node $j$. Due to continuity, we have $\state{u}^e_0 = \state{u}^{e-1}_N$ and $\state{u}^e_N = \state{u}^{e+1}_0$.

The volume term is computed by applying the SBP derivative matrix $\mat{Q} = \mat{M} \mat{D}$, with $\mat{M} = \mathrm{diag}(\omega_0, \ldots, \omega_N)$, $D_{ij} = \ell_j'(\xi_i)$, to the so-called volume numerical flux ${\state{f}}^{e,*}_{(j,k)} := {\state{f}}^{*}(\state{u}^e_j, \state{u}^e_k)$, a two-point flux function evaluated between nodes $j$ and $k$ of element $e$ that needs to be consistent with the continuous flux and symmetric in its two arguments. The particular choice of numerical volume fluxes allows one to generate flexible split-formulations of the non-linear PDE terms that help for de-aliasing and, when used for the compressible Euler equations, can equip the scheme with certain desirable properties, such as kinetic energy preservation or entropy conservation, e.g., \cite{Fisher2013,Fisher2013a,Carpenter2014,Gassner2013,Gassner2016,Renac2019}.

To derive a flux-differencing formula, we first rewrite the scheme \eqref{eq:CGSEM} with the skew-symmetric derivative matrix $\mat{S}\coloneqq 2\mat{Q}-\mat{B} = \mat{Q} - \mat{Q}^T$ leading to the semi-discretization for interior elements:

\begin{empheq}{align} \label{eq:CGSEM2} %[box=\fbox]
m_j \dot{\state{u}}^{a,e}_j 
+ &
\underbrace{
\sum_{k=0}^N S_{jk} \left( \state{f}^{e,*}_{(j,k)} \right)
}_{\mathrm{Volume \, term}}
+
\delta_{0j}
\underbrace{
\sum_{k=0}^N S_{Nk} \left( \state{f}^{e-1,*}_{(N,k)} \right)
}_{\mathrm{Left-element \, term}}
+
\delta_{Nj}
\underbrace{
\sum_{k=0}^N S_{0k} \left( \state{f}^{e+1,*}_{(0,k)} \right)
}_{\mathrm{Right-element \, term}}
= \state{0},
\end{empheq}
where we define the mass matrix entry as
\begin{equation}\label{eq:mass_entry}
    m_j := J^e \omega_j + \delta_{0j} J^{e-1} \omega_N + \delta_{Nj} J^{e+1} \omega_0.
\end{equation}

For elements at a physical boundary of the domain, we obtain an additional term that contributes to the surface integral of the normal flux.

\begin{figure}
    \centering
    \begin{tikzpicture}
\begin{axis}[
    xmin=-2.5, xmax=2.5,
    ymin=-3.2, ymax=1.5,
    xtick=\empty,
    ytick=\empty,
    width=12cm,
    height=5cm,
    axis line style={draw=none},
    enlargelimits
]

% Neighbor element q-2 (short segment)
\addplot[
    domain=-2.5:-2,
    smooth,
    thick,
    color=green
] {0.3*x^3};

% Element q-1
\addplot[
    domain=-2:0,
    smooth,
    thick,
    color=blue
] {0.3*x^3};

% Element q (continuous with q-1)
\addplot[
    domain=0:2,
    smooth,
    thick,
    color=red
] {0.3*x^3 - x};

% Neighbor element q+1 (short segment)
\addplot[
    domain=2:2.5,
    smooth,
    thick,
    color=green
] {0.3*x^3 - x - (x - 2) * x};

% LGL nodes for element q-1
\addplot[
    only marks,
    mark=*,
    mark size=1.5pt,
    color=black
] coordinates {
(-2,-2.5)
(-1.65,-2.5)
(-1,-2.5)
(-0.35,-2.5)
(0,-2.5)
};

% LGL nodes for element q
\addplot[
    only marks,
    mark=*,
    mark size=1.5pt,
    color=black
] coordinates {
(0,-2.5)
(0.35,-2.5)
(1,-2.5)
(1.65,-2.5)
(2,-2.5)
};

% Solution nodal values (markers on curve)
\addplot[
    only marks,
    mark=*,
    mark size=1.8pt,
    color=black
] coordinates {
(-2,{0.3*(-2)^3})
(-1.65,{0.3*(-1.65)^3})
(-1,{0.3*(-1)^3})
(-0.35,{0.3*(-0.35)^3})
(0,0)
(0.35,{0.3*(0.35)^3-0.35})
(1,{0.3*(1)^3-1})
(1.65,{0.3*(1.65)^3-1.65})
(2,{0.3*(2)^3-2})
};

% Node labels (lowered to avoid overlap)
\node at (axis cs:-2,-2.9) {$x^{q-1}_0$};
\node at (axis cs:-1.55,-2.9) {$x^{q-1}_1$};
\node at (axis cs:-1,-2.9) {$\cdots$};
\node at (axis cs:-0.05,-2.9) {$x^{q-1}_N \hspace*{-0.15cm} = \hspace*{-0.1cm} x^{q}_0$};

%\node at (axis cs:0,-3.15) {$x^{q}_0$};
\node at (axis cs:0.45,-2.9) {$x^{q}_1$};
\node at (axis cs:1,-2.9) {$\cdots$};
\node at (axis cs:2,-2.9) {$x^{q}_N$};

%\node at (axis cs:0,0.35) {$\mathbf{u}_{N}^{q-1}=\mathbf{u}_{0}^{q}$};

% element boundaries
\draw[dashed, thick] (axis cs:-2,-2.5) -- (axis cs:-2,1.5);
\draw[dashed, thick] (axis cs:0,-2.5) -- (axis cs:0,1.5);
\draw[dashed, thick] (axis cs:2,-2.5) -- (axis cs:2,1.5);

% subcell boundaries
\draw[dotted, thick, color=gray] (axis cs:-2-1/10,-2.5) -- (axis cs:-2-1/10,1.5);
\draw[dotted, thick, color=gray] (axis cs:-2+1/10,-2.5) -- (axis cs:-2+1/10,1.5);
\draw[dotted, thick, color=gray] (axis cs:-2+1/10+49/90,-2.5) -- (axis cs:-2+1/10+49/90,1.5);
\draw[dotted, thick, color=gray] (axis cs:-1/10-49/90,-2.5) -- (axis cs:-1/10-49/90,1.5);
\draw[dotted, thick, color=gray] (axis cs:-1/10,-2.5) -- (axis cs:-1/10,1.5);
\draw[dotted, thick, color=gray] (axis cs:+1/10,-2.5) -- (axis cs:+1/10,1.5);
\draw[dotted, thick, color=gray] (axis cs:+1/10+49/90,-2.5) -- (axis cs:+1/10+49/90,1.5);
\draw[dotted, thick, color=gray] (axis cs:2-1/10-49/90,-2.5) -- (axis cs:2-1/10-49/90,1.5);
\draw[dotted, thick, color=gray] (axis cs:2-1/10,-2.5) -- (axis cs:2-1/10,1.5);
\draw[dotted, thick, color=gray] (axis cs:2+1/10,-2.5) -- (axis cs:2+1/10,1.5);

% axes
\draw[thick,->] (-2.5,-2.5) -- (2.5,-2.5) node[anchor=north] {$x$};
\draw[thick,->] (-2.5,-2.5) -- (-2.5,1.5) node[anchor=west] {$\mathbf{u}$};

% element labels
\node at (axis cs:-1,-3.4) {$\Omega^{q-1}$};
\node at (axis cs:1,-3.4) {$\Omega^{q}$};

\end{axis}
\end{tikzpicture}
    \caption{Visualization of subcells within spectral elements, using Legendre-Gauss-Lobatto nodes.}
    \label{fig:subcells}
\end{figure}
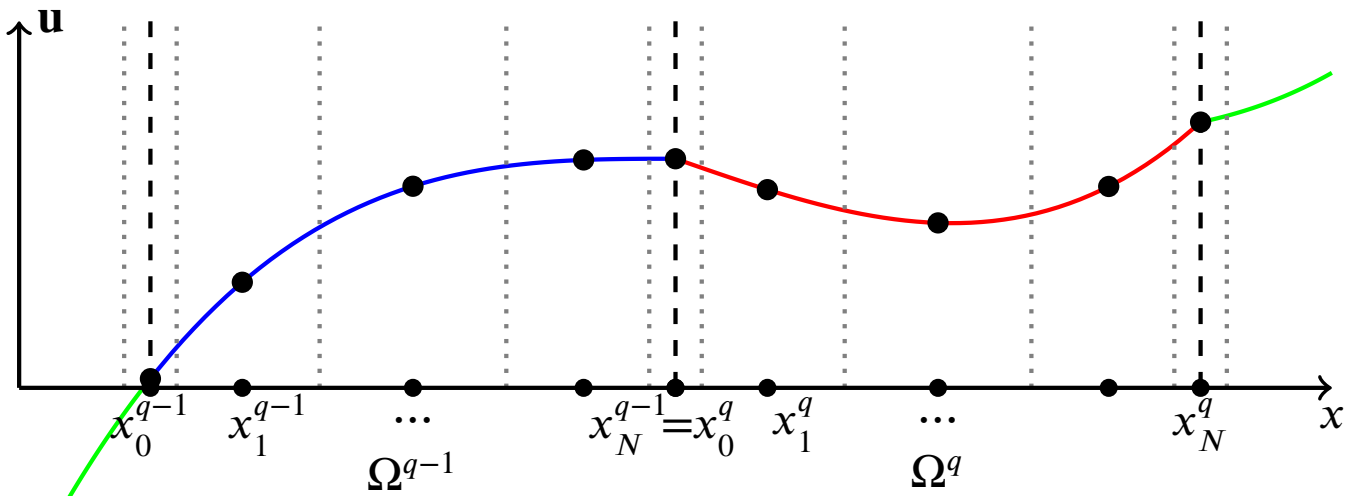

\subsection{Flux-Differencing Formula} \label{sec:fluxdiff}

\begin{proposition}\label{prop:fluxdiff}
It is possible to rewrite \eqref{eq:CGSEM2} as a flux-differencing formula,
\begin{equation} \label{eq:fluxdiff}
    m_j \dot{\state{u}}^{a,\CG}_j = 
    \stateG{\Gamma}^{\CG}_{(j,j-1)}
    -\stateG{\Gamma}^{\CG}_{(j,j+1)}
    ,
    \qquad
    j=0, \ldots, N,
\end{equation}
where the indexes $j=-1$ and $j=N+1$ refer to the nodes adjacent to the element (belonging to the left and right neighboring elements) and $\stateG{\Gamma}^{\CG}_{(j,k)}$ is the so-called staggered (or telescoping) ``flux'' between node $j$ and the \textbf{adjacent} node $k$.

The staggered fluxes are then defined as
\begin{align}
\stateG{\Gamma}^{e,\CG}_{(0,-1)}  &= -\sum_{m=0}^N S_{Nm} \state{f}^{e-1,*}_{(N,m)} 
\label{eq:leftFlux}
\\
\stateG{\Gamma}^{e,\CG}_{(j,k)} &= \sum_{l=0}^{\min(j,k)} \sum_{m=0}^N S_{lm} \state{f}^{e,*}_{(l,m)} 
\label{eq:innerFlux}
\\
\stateG{\Gamma}^{e,\CG}_{(N,N+1)} &= \sum_{k=0}^N S_{0k} \left( \state{f}^{e+1,*}_{(0,k)} \right)
\label{eq:rightFlux}
\end{align}
\end{proposition}

\begin{proof}
It suffices to evaluate \eqref{eq:fluxdiff} for the boundary nodes, $j=0$ and $j=N$, and for an internal node $j \notin \{0,N\}$. 

Moreover, we will require $\stateG{\Gamma}^{e,\CG}_{(0,-1)} = \stateG{\Gamma}^{e-1,\CG}_{(N-1,N)}$ and $\stateG{\Gamma}^{e,\CG}_{(0,1)} = \stateG{\Gamma}^{e-1,\CG}_{(N,N+1)}$ for symmetry.

We start with the last two identities. First of all, $\stateG{\Gamma}^{e,\CG}_{(0,1)} = \stateG{\Gamma}^{e-1,\CG}_{(N,N+1)}$ is clear from comparing \eqref{eq:innerFlux} with \eqref{eq:rightFlux}.

To prove $\stateG{\Gamma}^{e,\CG}_{(0,-1)} = \stateG{\Gamma}^{e-1,\CG}_{(N-1,N)}$, we manipulate \eqref{eq:innerFlux} to obtain:
\begin{align}\label{eq:lastFlux}
\stateG{\Gamma}^{e-1,\CG}_{(N-1,N)}  =&
    \sum_{l=0}^{N-1} \sum_{m=0}^N S_{lm} \state{f}^{e-1,*}_{(l,m)} 
    \nonumber\\
    =&
    \sum_{l=0}^{N} \sum_{m=0}^N S_{lm} \state{f}^{e-1,*}_{(l,m)} 
    -\sum_{m=0}^N S_{Nm} \state{f}^{e-1,*}_{(N,m)} 
    \nonumber\\
\mathrm{(Skew-symmetry~of~\mat{S})} \qquad
    =&
    \frac{1}{2} \sum_{l=0}^{N} \sum_{m=0}^N (S_{lm} - S_{ml}) \state{f}^{e-1,*}_{(l,m)} 
    -\sum_{m=0}^N S_{Nm} \state{f}^{e-1,*}_{(N,m)}  
    \nonumber\\
\mathrm{(re-index~\&~symmetry~of~\state{f}^*)} \qquad
    =&-\sum_{m=0}^N S_{Nm}\state{f}^{e-1,*}_{(N,m)}
    \nonumber\\
    =&: \stateG{\Gamma}^{e,\CG}_{(0,-1)}.
\end{align}

For the left boundary, $j=0$, we obtain
\begin{align*}
    m_0 \dot{\state{u}}^{a,\CG}_0 &= 
    \stateG{\Gamma}^{\CG}_{(0,-1)}
    -\stateG{\Gamma}^{\CG}_{(0,1)} \\
    &=
    -\sum_{m=0}^N S_{Nm} \state{f}^{e-1,*}_{(N,m)} 
    - 
    \sum_{m=0}^N S_{0m} \state{f}^{*}_{(0,m)},
\end{align*}
which is exactly equivalent to \eqref{eq:CGSEM2} for $j=0$.

For the right boundary, $j=N$, we obtain
\begin{align*}
    m_N \dot{\state{u}}^{a,\CG}_N &= 
    \stateG{\Gamma}^{\CG}_{(N-1,N)}
    -\stateG{\Gamma}^{\CG}_{(N,N+1)} \\
\mathrm{(use \eqref{eq:lastFlux})} \qquad
    &=-\sum_{m=0}^N S_{Nm} \left( \state{f}^{*}_{(N,m)} \right)
    - \sum_{k=0}^N S_{0k} \left( \state{f}^{e+1,*}_{(0,k)} \right)
\end{align*}
which is again exactly equivalent to \eqref{eq:CGSEM2} for $j=N$.

Finally, for an arbitrary internal degree of freedom, $j \notin \{0,N\}$, we obtain
\begin{align*}
    m_j \dot{\state{u}}^{a,\CG}_j =&
    \stateG{\Gamma}^{\CG}_{(j,j-1)}
    -\stateG{\Gamma}^{\CG}_{(j,j+1)}
    \\
    =&
    \sum_{l=0}^{j-1} \sum_{m=0}^N S_{lm} \state{f}^{*}_{(l,m)} 
    - \sum_{l=0}^{j} \sum_{m=0}^N S_{lm} \state{f}^{*}_{(l,m)} 
    \\
    =&
    - \sum_{m=0}^N S_{jm} \state{f}^{*}_{(j,m)},
\end{align*}
which is the desired result.
\end{proof}

\begin{remark}
If we do not use the skew-symmetric matrix $\mat{S}$ (that contains the boundary matrix) but  $\mat{Q}$, then we obtain additional terms in \eqref{eq:lastFlux}:
\begin{align}\label{eq:lastFlux2}
\stateG{\Gamma}^{e-1,\CG}_{(N-1,N)}  =&
    2\sum_{l=0}^{N-1} \sum_{m=0}^N Q_{lm} \state{f}^{e-1,*}_{(l,m)} 
    \nonumber\\
    =&
    \sum_{l=0}^{N-1} \sum_{m=0}^N S_{lm} \state{f}^{e-1,*}_{(l,m)} 
    - \state{f}^{e-1,*}_{(0,0)} 
    \nonumber\\
    =&
    \sum_{l=0}^{N} \sum_{m=0}^N S_{lm} \state{f}^{e-1,*}_{(l,m)} 
    -\sum_{m=0}^N S_{Nm} \state{f}^{e-1,*}_{(N,m)} 
    - \state{f}^{e-1,*}_{(0,0)}
    \nonumber\\
\mathrm{(Skew-symmetry~of~\mat{S})} \qquad
    =&
    \frac{1}{2} \sum_{l=0}^{N} \sum_{m=0}^N (S_{lm} - S_{ml}) \state{f}^{e-1,*}_{(l,m)} 
    -\sum_{m=0}^N S_{Nm} \state{f}^{e-1,*}_{(N,m)}  
    - \state{f}^{e-1,*}_{(0,0)}
    \nonumber\\
\mathrm{(re-index~\&~symmetry~of~\state{f}^*)} \qquad
    =&-\sum_{m=0}^N S_{Nm} \state{f}^{e-1,*}_{(N,m)}
    - \state{f}^{e-1,*}_{(0,0)}
    \nonumber\\
    =&-2\sum_{m=0}^N Q_{Nm} \state{f}^{e-1,*}_{(N,m)}
    + \state{f}^{e-1,*}_{(N,N)} - \state{f}^{e-1,*}_{(0,0)} 
\end{align}
In other words, the flux-differencing formula requires the use of the matrix $\mat{S}$ to meet the symmetry condition.
\end{remark}
The skew-symmetry of $\mat{S}$ being a requirement for symmetry of the staggered flux is also discussed in \cite{ruedaramirez2026wellbalancedshallowwater}. It is shown that the matrix gives the same staggered flux between two subcells even under a reversal of node indices, making it provably independent of the orientation of the mesh or node ordering.

\subsubsection{Local Projection Stabilization}
Local projection stabilization or LPS is a method to reduce high frequency oscillations where the solution is underresolved \cite{Hicken2019}. Numerical dissipation is added based on the difference between a "resolution sensor" and a localised version of the same. While the sensor can simply be the gradient of the state vector, we use a deviatoric stress tensor $\tau$ with unit viscosity for the momentum components, as this is more consistent with the equations for a compressible gas:
\begin{equation}
    \mat{\tau} = \nabla \mathbf{v} + {\nabla \mathbf{v}}^{T} - \frac{2}{3}\nabla\cdot\mathbf{v}\mat{I}
\end{equation}
Here \textbf{v} is the velocity vector corresponding to the conserved state.
We use the density gradient as the sensor for density itself, while for the internal energy we use the temperature gradient.

For simplicity, we will take the resolution sensor to be the gradient of a particular state variable $\phi$. To incorporate LPS into the subcell limiting method, we begin by calculating the usual CGSEM gradient (in 1D, the ordinary spatial derivative):

\begin{empheq}{align} \label{eq:LPS_grad} %[box=\fbox]
\big(J^e \omega_j + \delta_{0j} J^{e-1} \omega_N &+ \delta_{Nj} J^{e+1} \omega_0 \big) \left(\partial_x {\phi}\right)^e_j =
\nonumber
\\
&
\underbrace{
\sum_{k=0}^N Q_{jk} \left( {\phi}^{e}_{k} \right)
}_{\mathrm{Volume \, term}}
+
\delta_{0j}
\underbrace{
\sum_{k=0}^N Q_{Nk} \left( {\phi}^{e-1}_{k} \right)
}_{\mathrm{Left-element \, term}}
+
\delta_{Nj}
\underbrace{
\sum_{k=0}^N Q_{0k} \left( {\phi}^{e+1}_{k} \right)
}_{\mathrm{Right-element \, term}},
\end{empheq}

The gradient is then calculated once again, \textbf{discarding the contributions from the left and right neighboring elements}. This gives a localized version of the gradient that, in principle, discards oscillatory features across multiple elements. We will denote this $P\phi$:

\begin{equation} \label{eq:LPS_grad2} %[box=\fbox]
\big(J^e \omega_j \big) (P\phi)^e_j =
\sum_{k=0}^N Q_{jk} \left( \phi^{e}_{k} \right)
\end{equation}
We define the LPS flux:
\begin{equation} \label{eq:LPS_flux} %[box=\fbox]
 \state{f}^{e,\mathrm{LPS}}_{j} = \nu^e\big( P \phi^e_j - (\partial_x{\phi})^e_j \big)
\end{equation}
The parameter $\nu^e$ is a viscosity used to ensure the rate of dissipation is comparable to the rate of advection. It is proportional to the effective wave speed in the element, the average distance between element nodes $\frac{h^{e}}{p}$, and a constant tuning factor $\theta = 0.5$: 
\begin{equation} \label{eq:LPS_tau} %[box=\fbox]
\nu^e= \theta \big(v^e+c^e\big) \frac{h^{e}}{p}
\end{equation}
where $v^e$ and $c^e$ are the maximum flow speed and maximum speed of sound within the element respectively. This viscosity is chosen as it is shown to stabilise the CG discretization of linear advection in a variational multiscale method of Lohmann \cite{LOHMANN2017} and is also used in \cite{Kuzmin2020entropyconserve}.

With this setup, we obtain a flux that is nonzero only on the boundaries between elements. This makes it similar to the edge stabilization of Burman and Hansbo \cite{BurmanHansboStabilization}, which adds a term proportional to the "jump" in gradient of the state across elements. The overall dissipative term added to the time evolution of the state is
\begin{empheq}{align} 
    s_j^{e,\mathrm{LPS}} &=  -\int_{\Omega_e} \partial_x v_j  \cdot  \state{f}^{e,\text{LPS}} \d x 
    \nonumber
    \\
    &=  -\bigg[-
     \delta_{0j}\state{f}^{e,\text{LPS}}_{j}
    + 
     \delta_{Nj}\state{f}^{e,\text{LPS}}_{j} - \int_{\Omega_e} v_j  \cdot \partial_x \state{f}^{e,\text{LPS}}\d x\bigg] \nonumber
    \\
    &= -\sum_{k=0}^N (B-Q)_{jk} \state{f}^{e,\text{LPS}}_{k}
    ~~
\end{empheq} 

\begin{remark}
Since the LPS flux is differentiated with a standard (non-split) CGSEM operator, there is no need for the matrix to be skew-symmetric when constructing staggered fluxes. Hence the matrix $\mat{B}-\mat{Q}$ may be used instead of the skew-symmetric $\mat{S}$ used for the CG flux:

\begin{align}
\stateG{\Gamma}^{e,\mathrm{LPS}}_{(0,-1)}  &= -\sum_{m=0}^N (B-Q)_{Nm} \state{f}^{e-1,\mathrm{LPS}}_{m} 
\label{eq:leftFluxLPS}
\\
\stateG{\Gamma}^{e,\mathrm{LPS}}_{(j,k)} &= \sum_{l=0}^{\min(j,k)} \sum_{m=0}^N (B-Q)_{lm} \state{f}^{e,\mathrm{LPS}}_{m} 
\label{eq:innerFluxLPS}
\\
\stateG{\Gamma}^{e,\mathrm{LPS}}_{(N,N+1)} &= \sum_{k=0}^N (B-Q)_{0k} \state{f}^{e+1,\mathrm{LPS}}_{k}
\label{eq:rightFluxLPS}
\end{align}
After being recast in this form, the LPS flux can be added to the advective flux in the staggered flux formula.

\end{remark}
\subsection{Subcell Limiting}

Now that the high-order CGSEM advective term has been written as a flux-differencing formula, we follow the strategies presented in \cite{Hennemann2020,Pazner2020,Rueda-Ramirez2021,Rueda-Ramirez2020,RUEDARAMIREZ2022} and write a convex combination of the high-order term with a robust low-order FV method.

The convex combination can be done in an element-wise manner, so that the full time derivative of the state is 
\begin{equation} \label{eq:Elem_blend}
\dot{\state{u}}_{j} = (1-\alpha) \dot{\state{u}}_{j}^{a,\CG} + \alpha \dot{\state{u}}_{j}^{a,\FV} + \dot{\state{u}}_{j}^{\nu,\CG} \quad \forall j,
\end{equation}
where $\dot{\state{u}}_{j}^{a,\CG}$, $\dot{\state{u}}_{j}^{\nu,\CG}$ are the time derivatives due to the high-order advective and viscous terms, $\dot{\state{u}}_{j}^{a,\FV}$ is a robust low-order FV semidiscretization of the advective term, and $\alpha$ is a piece-wise constant blending coefficient that is selected per-element. However, the new flux-differencing formula enables the use of subcell-wise limiting of the advective term. The time derivative due to advection is written as
\begin{equation} \label{eq:Subcell_blend}
m_j \dot{\state{u}}^{a}_{j} =
\left(
  \stateG{\Gamma}_{(j,j-1)}
- \stateG{\Gamma}_{(j,j+1)}
\right),
\end{equation}
where each interface flux $\stateG{\Gamma}_{(\cdot,\cdot)}$ is computed as a convex combination of high-order and FV fluxes,
\begin{equation}\label{eq:Subcell_blend2}
    \stateG{\Gamma}_{(j,k)} = (1-\alpha_{(j,k)}) (\stateG{\Gamma}^{\CG}_{(j,k)}+\stateG{\Gamma}^{\mathrm{LPS}}_{(j,k)}) + \alpha_{(j,k)} \stateG{\Gamma}^{\FV}_{(j,k)}.
\end{equation}
An individual blending coefficient $\alpha_{(j,k)}$ can be selected for each interface between any two adjacent nodes, $j$ and $k$, to impose positivity, entropic or non-oscillatory constraints to the numerical scheme.

With this subcell limiting strategy, every element has a collection of local blending factors $\alpha_{(j,k)}$ that determine locally the amount of FV mixed to the high-order advective term. 
\eqref{eq:Subcell_blend}-\eqref{eq:Subcell_blend2} leads to a more localized and smaller dissipation than element-wise limiting \eqref{eq:Elem_blend}, and each of the limiting strategies discussed henceforth are carried out at the subcell level.

\subsubsection{Split-form}
\label{sec:split-form}
As an example of a two-point flux that may be used in the high-order scheme, we use the kinetic-energy-preserving split form of Pirozzoli, described in \cite{PIROZZOLI20107180}:
\begin{equation}
\frac{\partial{\rho u \phi}}{\partial x} = \frac{1}{4}\frac{\partial{\rho u \phi}}{\partial x} + \frac{1}{4}\bigg(u\frac{\partial{\rho \phi}}{\partial x} + \rho  \frac{\partial{u\phi}}{\partial x} + \phi  \frac{\partial{\rho u}}{\partial x}\bigg) + \frac{1}{4}\bigg(\rho u\frac{\partial{\phi}}{\partial x} + \rho \phi \frac{\partial{u}}{\partial x} + u\phi  \frac{\partial{\rho}}{\partial x} \bigg)   
\end{equation}
where $\phi$ is unity for the density flux, a component $u_i$ of the velocity for the momentum flux, and the specific enthalpy $H$ for the energy flux, with
\begin{equation}
    H = \frac{\gamma p}{(\gamma-1)\rho} + \frac{u^2}{2}
\end{equation}

In calculating the two-point flux, the normal vector $\mathbf{n}$ represents the orientation of the "surface" between the two subcells. It is computed as the average of the normal vector at each subcell, given by the product of the mapping Jacobian determinant ${J}$ with the reference-space basis vector $\textbf{a}^{\xi}_j$, where $\xi$ is a coordinate direction on the reference element. While not necessary in a 1D discretization, this "metric dealiasing" is required to ensure that the flux is symmetric in its two arguments on curvilinear meshes \cite{RUEDARAMIREZEntropyStableGauss}:
\begin{equation} \label{eq:twoPointNormals}
     {\mathbf{n}}_{(j,k)} = \frac{1}{2}\big((J\textbf{a}^{\xi})_j + (J\textbf{a}^{\xi})_k \big)
\end{equation}

We construct the two-point flux ${\state{f}}^{e,*}_{(j,k)}$ as follows. The double bracket $\{\{\cdot\}\}$ notation represents the arithmetic mean of a quantity between the two nodes. Meanwhile, the $x$ superscript for the velocity $\mathbf{v}$, momentum $\mathbf{q}$ and normal vector ${\mathbf{n}}$ represents a direction in physical space as opposed to reference space.

\begin{align}
    f^{e,\rho}_{(j,k)} &=\{\{\rho\}\}_{(j,k)} \{\{{\mathbf{v}} \cdot {\mathbf{n}}\}\}_{(j,k)}\nonumber \\
    f^{e,{\mathbf{q}}^{x}}_{(j,k)} &=f^{\rho}_{(j,k)}\{\{{\mathbf{v}}^{x}\}\}_{(j,k)} + \{\{p\}\}_{(j,k)}{\mathbf{n}}^{x} \nonumber \\
    f^{e,e}_{(j,k)} &=f^{\rho}_{(j,k)}\{\{H\}\}_{(j,k)}
\end{align}
The equivalence of this flux to the split form can be seen by discretizing the derivatives and using (\ref{eq:CGSEM}) to read off the flux components.

Each case shown in Section \ref{sec:Results} is run using this split form.
\subsubsection{Low-order scheme}
For the low-order scheme, we directly take the advective flux at each subcell from the Euler equations:
\begin{align}
    f^{\rho}_{j} &=\rho_j (\textbf{v}_j \cdot \mathbf{{n}}) \nonumber \\
    f^{\textbf{q}^{x}}_{j} &=f^{\rho}_{j}\textbf{v}^{x}_j + p_j \mathbf{{n}}^{x} \nonumber \\
    f^{e}_{j} &=f^{\rho}_{j}e_j + p_j(\textbf{v}_j \cdot \mathbf{{n}})
\end{align}
The normal vector ${\textbf{n}}$ is calculated using the formula of Hennemann et al. \cite{Hennemann2020}, as if the simple average (\ref{eq:twoPointNormals}) is used, the low-order method fails to be free-stream-preserving (FSP). Thus, for adjacent subcells we have
\begin{equation} \label{eq:lowOrderNormal}
     {\mathbf{n}}_{(j,k)} = (J\textbf{a}^{\xi})_0 + \sum_{l=0}^{\mathrm{min}(j,k)}\sum_{m=0}^{N}{\mathbf{Q}}_{lm}(J\textbf{a}^{\xi})_m
\end{equation}
The final low-order flux is then calculated as the local Lax-Friedrichs flux (\cite{ToroRiemannSolvers}, ch. 10.5):
\begin{equation}\label{eq:fv_method_def}
    \state{\Gamma}_{(j,k)}^{\FV} = \frac{1}{2}(\state{f}_j + \state{f}_k) - (k-j)\frac{\lambda}{2}({\textbf{u}_k - \textbf{u}_j})
\end{equation}

\subsubsection{Antidiffusive Flux}
To apply different limiting strategies in sequence, we introduce the antidiffusive flux between \textbf{adjacent} nodes $j$ and $k$: \begin{equation}\label{eq:flux_antidiff}
    \Delta\stateG{\Gamma}_{(j,k)} = (j-k) \big( \stateG{\Gamma}^{\CG}_{(j,k)}+\stateG{\Gamma}^{\mathrm{LPS}}_{(j,k)}  - \stateG{\Gamma}^{\FV}_{(j,k)}\big)\end{equation}
We express the final flux used as a sum of the finite volume flux and a limited form of the antidiffusive flux:
\begin{equation}\label{eq:high_order_flux}
        \stateG{\Gamma}_{(j,k)} =  \stateG{\Gamma}^{\FV}_{(j,k)}+ (j-k)\Delta\stateG{\Gamma} ^{\mathrm{lim}}_{(j,k)}
\end{equation}
With this formulation, we apply the limiting strategies to the antidiffusive flux, so that each limiter can only bring the final flux closer to the FV flux. This means each limiter can add dissipation to the solution where needed, with the result still being a convex combination of the high-order and low-order fluxes.

We present a list of the indicators used to stabilise the solution, broadly divided into two categories: heuristic indicators, and indicators that provably preserve certain bounds.
\subsubsection{Heuristic indicators}
Heuristic blending strategies work by inspecting the solution at the previous timestep and predicting where strong gradients or other problematic situations are likely to occur. We present the Ducros indicator, outlined in \cite{Hendrickson2018}.

\begin{align} \label{eq:Ducros_sensor}
   D_j &= \frac{4}{3}\frac{(\nabla \cdot v_j)^2}{(\nabla \cdot v_j)^2 + |\nabla \times v_j|^2 + \epsilon} \nonumber\\
   \Theta_j &=\frac{(\nabla \cdot v_j)^2}{(\nabla \cdot v_j)^2 + \big(\frac{|v_j|}{h}\big)^2 + \epsilon}\nonumber \\
    \alpha_j &= \min{(D_j\Theta_j,1)}
\end{align}
Here $v_j$ represents the flow velocity at node $j$.
$\epsilon$ is used to prevent division by zero and can be set slightly higher than the machine precision.

As written, the  $D_j$ term uses the vorticity of the flow velocity to detect areas of dilatational fluctuation, as opposed to rotational fluctuations. This means it will preserve features that are not shocks, such as Kelvin-Helmholtz instabilities. However, the sensor will also have high values (close to 1) in regions of low vorticity, even if dissipation is not needed. Therefore, it is multiplied by the $\Theta_j$ term to restrict the sensor only to regions where discontinuities are likely to occur, using the "cutoff frequency" $\frac{|v_j|}{h}$.

\subsubsection{Bounds-preserving techniques}\label{sec:bounds}
As well as heuristic limiters, we implement two monolithic convex limiting (MCL) techniques that provably keep the solution within particular bounds. This is necessary to prevent simulations from crashing due to unphysical situations, such as negative densities. We refer to \cite{RUEDARAMIREZ2022} for previous implementations.
\subsubsection{Positivity limiter}
\label{sec:positivity-limiter}
Once the high-order advective flux between two nodes is calculated, it can be limited based on whether the application of the flux would cause the density at one of the nodes to drop below a certain threshold. Note that this is only guaranteed to preserve positivity if the viscous flux is absent (as in the compressible Euler equations). However, even for the full Navier Stokes equations, the limiter helps to stabilize the density and pressure near oscillatory artifacts, such as around shocks.
\begin{proposition}\label{prop:positivity}
When there is no viscous flux, given a positive density $\rho_j^{n}$ at interior node $j$ and timestep $n$, to keep $\rho_j^{n+1}$ above the threshold \begin{equation}
\rho_j^{n+1} >\min(\rho_j^{n},\beta \bar{\rho}_{(j,j-1)}^{\mathrm{FV},n},\beta \bar{\rho}_{(j,j+1)}^{\mathrm{FV},n})
\end{equation} with $0<\beta<1$, it is sufficient (assuming the CFL condition is satisfied) to bound the antidiffusive fluxes:
\begin{align}
    \Delta\Gamma^{\rho,\mathrm{lim}}_{(j,j-1)} &> -\lambda_{(j,j-1)}(1-\beta)\bar{\rho}^{\mathrm{FV}}_{(j,j-1)} \nonumber\\\label{eq:positivity-limiter-condition}
    \Delta\Gamma^{\rho,\mathrm{lim}}_{(j,j+1)} &> - \lambda_{(j,j+1)}(1-\beta)\bar{\rho}^{\mathrm{FV}}_{(j,j+1)}
\end{align}
where $\bar{\rho}_{(j,k)}^{\mathrm{FV}}$ is the density of the finite-volume bar state between the nodes $j$ and $k$: 
\begin{equation}\label{eq:bar_state_def}
    \bar{\rho}_{(j,k)}^{\mathrm{FV}} = \frac{1}{2}(\rho_j + \rho_k) - \frac{j-k}{2\lambda_{(j,k)}}({f_j - f_k})
\end{equation}
and $\lambda_{(j,k)}$ is an upper bound for the maximum wave speed of the corresponding Riemann problem.
\end{proposition}

\begin{proof}
For readability, any quantity without a timestep superscript is taken to be at timestep $n$. Also, as it is assumed that the viscous flux is absent, we will make no distinction between the time derivative due to the advective term and that of the full state.

To derive the exact condition needed on the antidiffusive flux, we re-write the forward time-stepping equation for the discretization. A high-order flux-differencing scheme, for example \eqref{eq:Subcell_blend}, can be evolved with a generic forward Euler method as follows:
\begin{equation}
    \state{u}_{j}^{n+1} = \state{u}_{j}^{n} + \frac{\Delta t}{m_j}(\stateG{\Gamma}_{(j,j-1)}-\stateG{\Gamma}_{(j,j+1)})
\end{equation}
where the fluxes $\stateG{\Gamma}$ are taken at the faces between subcell $j$ and its two neighbors $j-1$ and $j+1$. Rueda-Ramirez et al. showed in \cite{rueda2023monolithic} that this can be re-written as a convex combination of the initial state with \textbf{high-order} bar states on either side:
\begin{equation}\label{eq:convex_combo_pos}
    \state{u}_{j}^{n+1} = \bigg(1-\frac{\Delta t}{m_j}(\lambda_{(j,j-1)} +\lambda_{(j,j+1)})\bigg)\state{u}_{j}^{n} + \frac{\Delta t}{m_j}\lambda_{(j,j-1)}\bar{\state{u}}_{(j,j-1)}+\frac{\Delta t}{m_j}\lambda_{(j,j+1)}\bar{\state{u}}_{(j,j+1)}
\end{equation}
The high-order bar states are defined by adding an antidiffusive term to the low-order bar state
\begin{equation}\label{eq:high_order_bar_state}
    \bar{\state{u}}_{(j,j-1)} = \bar{\state{u}}^{\mathrm{FV}}_{(j,j-1)} + \frac{1}{\lambda_{(j,j-1)}}( \Delta\state{\Gamma}_{(j,j-1)})
\end{equation}
Note that, unlike the low-order bar state, the high-order bar state is in general not symmetric due to the skew-symmetric antidiffusive flux.
The low-order bar state \eqref{eq:bar_state_def} was shown by Guermond and Popov to preserve convex invariants in \cite{Guermond2016Invariant}, including positivity. We will try to ensure that the high-order bar states mimic this property, and that \eqref{eq:convex_combo_pos} is in fact a convex combination (equivalent to the CFL condition being satisfied).

Since the high-order bar states are based on the high-order fluxes $\stateG{\Gamma}$, we can limit the antidiffusive flux to ensure boundedness above a certain threshold. Without loss of generality, we examine the "left" bar state,  $\bar{\rho}_{(j,j-1)}$:
\begin{equation}
    \bar{\rho}_{(j,j-1)} = \bar{\rho}^{\mathrm{FV}}_{(j,j-1)} + \frac{1}{\lambda_{(j,j-1)}}( \Delta\Gamma^{\rho}_{(j,j-1)})
\end{equation}
Bounding the high-order bar state below by $\beta\bar{\rho}^{\mathrm{FV}}_{j,j-1}$, we obtain the following condition on the antidiffusive flux:
\begin{equation}
    \Delta\Gamma^{\rho,\mathrm{lim}}_{(j,j-1)} > -\lambda_{(j,j-1)}(1-\beta)\bar{\rho}^{\mathrm{FV}}_{(j,j-1)}
\end{equation}
A similar condition can be derived at the other face of subcell $j$.
Finally, for \eqref{eq:convex_combo_pos} to be a convex combination, we require the coefficients of the three states to be be positive and sum to 1. The coefficient of the state $\state{u}_j^n$ gives the CFL condition:
\begin{equation}\label{eq:cfl_convex}
    \frac{\Delta t}{m_j}(\lambda_{(j,j-1)} +\lambda_{(j,j+1)})<1
\end{equation} 
As $\lambda_{(j,j-1)}$ and $\lambda_{(j,j+1)}$ are positive by definition, \eqref{eq:cfl_convex} is enough to ensure the coefficients of the high-order bar states are also positive and smaller than 1. The three coefficients also sum to 1, by construction. Thus, for $\Delta t$ small enough, the lower bound on $\rho_j^{n+1}$ is satisfied. This completes the proof.
\end{proof}
We choose the positivity factor $\beta = 0.1$, as in practice this usually means the bound on $\rho_j^{n+1}$ is much smaller than the density at the previous step. Hence the limiter only dissipates where necessary to preserve positivity.

Since strong-stability-preserving (SSP) Runge-Kutta timesteppers can be written as a series of forward Euler steps, positivity is preserved for these methods. Such timesteppers are implemented in SOD2D. For the compressible Euler equations, the limiter provably safeguards the scheme against negative densities, caused by oscillations around discontinuities, in a locally conservative manner. As a result, it allows analysis of challenging cases that would not otherwise be possible.

For preserving positivity of pressure, we use the "sharp" limiter of Rueda-Ramirez et al., described in \cite{rueda2023monolithic}. All components of $\Delta\stateG{\Gamma}^{\mathrm{lim}}_{(j,k)}$ are multiplied by a synchronised scaling factor to ensure the pressure corresponding to each high order bar state is positive:
\begin{equation}
    \bar{\rho}^{\mathrm{lim}}_{(j,k)}\bar{e}_{(j,k)}^{\mathrm{lim}} - \frac{\norm{\bar{q}_{(j,k)}^{\mathrm{lim}}}^2}{2} > 0 
\end{equation}
Again, if the CFL condition (\ref{eq:cfl_convex}) is satisfied, this is sufficient to ensure positivity.
\subsubsection{Minmax limiter}
Following \cite{rueda2023monolithic}, we also bound the advective flux at node $j$ to bound the final density between the current density $\rho_j$, and the densities of the two (high-order) bar states between node $j$ and its neighbor nodes $j+1$ and $j-1$. Following a similar derivation to that of the positivity limiter, we bound the two high-order bar state densities above and below by the two low-order bar state densities. In this way, the following condition on the antidiffusive flux is obtained: \begin{equation}\label{eq:minmax-limiter-condition}
    \lambda_{(j,j-1)}\mathrm{min}\big(\bar{\rho}^{\mathrm{FV}} - \rho_{\mathrm{min,j-1}},\rho_{\mathrm{max,j}}-\bar{\rho}^{\mathrm{FV}}\big)
    \geq
    \Delta\Gamma^{\rho,\mathrm{lim}}_{(j,j-1)} \geq
    -\lambda_{(j,j-1)}\mathrm{min}\big(\rho_{\mathrm{max,j-1}}-\bar{\rho}^{\mathrm{FV}},\bar{\rho}^{\mathrm{FV}}-\rho_{\mathrm{min,j}}\big)
\end{equation}
The bounding densities, e.g. $\rho_{\mathrm{max,j}}$ are calculated as
\begin{equation}
     \rho_{\mathrm{max,j}} = \mathrm{max}(
     \bar{\rho}^{\mathrm{FV}}_{(j,j+1)},\bar{\rho}^{\mathrm{FV}}_{(j,j-1)})
\end{equation}
Again, this bound is only guaranteed for the compressible Euler equations, as no limiting is carried out on the diffusive term.
This limiter tends to be far more dissipative than the positivity limiter on its own, as we introduce an upper bound to the density and a higher \textit{lower} bound than used in the positivity limiter. This can be problematic, in that it may prevent small-scale structures from forming that would normally be expected in high-order simulations. For this reason,  we restrict the part of the domain on which the limiter can act. In particular, we use a heuristic sensor, such as the Ducros sensor, to detect areas where dissipation is needed, and then activate the minmax limiter only within those regions. This allows richer structures to form in certain cases. See Section \ref{sec:Results} for examples.
\subsection{Solver Implementation}
The method is implemented within SOD2D, a GPU-enabled CGSEM solver using collocated LGL quadrature, written in Fortran \cite{sod2dOrigPaper}. At time of writing, the solver may be found at: \url{https://gitlab.com/bsc_sod2d/sod2d_gitlab}.

To calculate the staggered fluxes within an element, the sum outlined in (\ref{eq:innerFlux}) is sequentially built up along each line in the corresponding reference direction. Due to the telescoping nature of the sum, the staggered flux at each interface between nodes becomes part of the flux calculated at "later" interfaces, so that only one full sum needs to be done per line. The surface terms described in Equations \ref{eq:leftFlux} and \ref{eq:rightFlux} are then added separately. 
Given the high number of calls to the numerical flux function, the exact two-point flux (see Section \ref{sec:CGSEMDisc} and \ref{sec:split-form}) used is defined at compile time, and a generic string is bound to call the chosen flux. This makes the flux computation as quick as possible by minimizing branching, while still making it possible to conveniently compare the different split forms.
Meanwhile, the LPS flux is calculated by first calculating the "local" version of the gradients within each element, then adding the local gradient across shared element nodes to get the global version. Once the gradients are subtracted as shown in (\ref{eq:LPS_flux}), the result is a flux whose support is the set of nodes belonging to more than one element. The antidiffusive flux is then calculated and limited according to the relevant limiting strategies. A five-stage fourth-order strong-stability-preserving Runge-Kutta timestepper is used for the time integration. Hence, for the compressible Euler equations, a suitably small timestep guarantees positivity of density and pressure using the relevant limiter.

As the staggered flux calculations are local to each element, CPU parallelization is readily achieved by communicating the final time derivative calculated by neighboring MPI ranks at their shared nodes. Meanwhile, GPU acceleration is performed using the OpenACC paradigm. Compiler directives within the Fortran code are used to copy data to the GPU and efficiently accelerate element-level loops. Atomic updates are needed when adding the computed derivatives at nodes that belong to multiple elements, to prevent race conditions.
\section{Results} \label{sec:Results}
To demonstrate the effects of the techniques described in Section \ref{sec:Numerics}, we present its results in several cases. The first case is a constant-velocity advective case, the results of which are compared against analytical solutions (using the method of manufactured solutions \cite{mmsExample1,mmsExample2}). This validates that the implemented scheme exhibits the $h$-convergence properties expected from a high-order CGSEM method. 

The other five cases each feature shocks or high density gradients that are difficult to capture with standard discretizations. Section \ref{sec:cyl-channel-flow} presents a channel flow moving around a cylinder at Mach 3.
Section \ref{sec:forward-facing-step} shows a channel flow over a forward-facing step, also at Mach 3, to compare CGSEM to DGSEM. In Section \ref{sec:astro-jet} we present a fast, high-density jet from an astrophysical source (e.g. pulsar) flowing into a region of lower-density gas, corresponding to a Mach number of about 2000. Section \ref{sec:khi-instability} shows the Kelvin-Helmholtz instability that arises at the boundary between two regions of gas at different densities, moving in opposite directions. The final case in Section \ref{sec:airfoil} studies the shock-boundary layer interaction in the transonic flow over an ONERA OAT15A \cite{oneraAirfoil} airfoil.

Each case, with the exception of the airfoil, uses the compressible Euler equations. Positivity of density and pressure (as described in Section \ref{sec:positivity-limiter}) can hence be guaranteed for these cases with suitable CFL. Meanwhile, the airfoil is simulated using the full Navier-Stokes equations.

\subsection{Method of Manufactured Solutions}
The case used in the method of manufactured solutions (MMS) propagates an inviscid wave, of constant velocity but varying density and pressure, on the periodic 3D domain [-1,1]³. The analytical solution is:
\begin{align}
    &\theta = \pi(x+y+z - \omega t)\nonumber \\
    &c = \alpha \sin(\theta) +2 \nonumber \\
    &\rho(x,y,z,t) = c\nonumber \\
    &q_x(x,y,z,t) = q_y(x,y,z,t) = q_z(x,y,z,t) = c \nonumber \\
    &E(x,y,z,t) = c^2
\end{align}
with $\alpha$ = 0.1 and $\omega$ = 0.6.
\begin{figure}
\centering
\includegraphics[width=\linewidth/2]{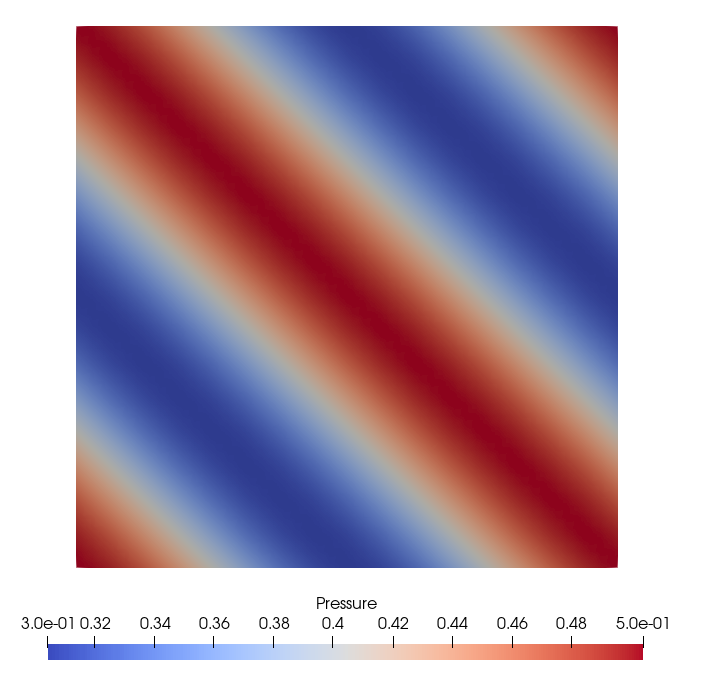}
\caption{Pressure plot of the case used in MMS.}
\label{fig:mms-pressure-plot}
\end{figure}
By simulating this case from the initial condition to $t$ = 1.0 s, then taking the L² norm of the difference of the density $\rho$ from the analytical solution, we measure the $h$-convergence of the method under mesh refinement. We use the polynomial orders $p$ = 3 and $p$ = 4, each with \textbf{uniform} meshes of 4³, 6³, 8³, 10³, and 16³ spectral elements.
\begin{figure}
\centering
\includegraphics[width=\linewidth/2]{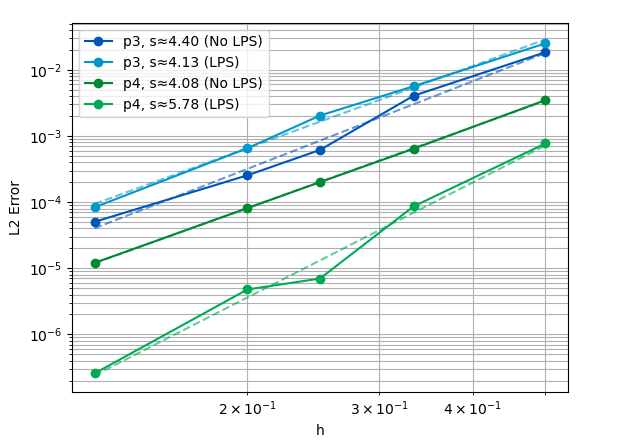}
\caption{Change in L² error under $h$-refinement for the $p$ = 3 and $p$ = 4 MMS meshes, with and without LPS, using the flux differencing formulae without any limiters. Experimental orders of convergence are shown in the line labels.}
\label{fig:mms-experimental-orders}
\end{figure}
In Figure \ref{fig:mms-experimental-orders}, $s$ in each line label represents the experimental order of convergence for each polynomial order. As the element structure of the meshes is uniform, we attain a convergence $\mathcal{O}(h^{p+1})$ for $p$ = 3 and $\mathcal{O}(h^{p})$ for $p$ = 4. It should be noted that this also occurs using the usual CGSEM discretization of the convective term in SOD2D, where no staggered fluxes are calculated.

Using the implementation of LPS described in Section \ref{sec:Numerics}, the $h$-convergence for $p$ = 4 is improved to at least $\mathcal{O}(h^{p+1})$. For $p$ = 3, although the constant factor of the error is increased, the order is unaffected. These results verify that the implementation of the flux-differencing formula is indeed equivalent, in terms of convergence, to the usual CGSEM discretization.

\subsection{Supersonic Channel Flow around a Cylinder}
\label{sec:cyl-channel-flow}
We study the 2D inviscid channel flow around a cylinder of diameter 0.5, centered at the origin, in the domain $[-0.75, 4.0] \times [-1.0, 1.0]$. The domain is filled with a diatomic ($\gamma =  1.4$) gas. The following initial conditions are applied uniformly in the domain, with the velocity fixed at the inlet:
\begin{align}
\label{eq:channel_flow_conditions}
    &u_x = 3.0, u_y = 0.0  \nonumber \\
    &\rho = 1.4, \; p = 1.0,  \; T = 1.0
\end{align}
These conditions give a speed of sound equal to unity, so that the Mach number is 3.
Free-slip boundary conditions are imposed at the cylinder, as well as at the top and bottom of the domain. We set the polynomial order $p=4$.

\subsubsection{Positivity Limiter}
\begin{figure}
\includegraphics[width=0.8\linewidth]
{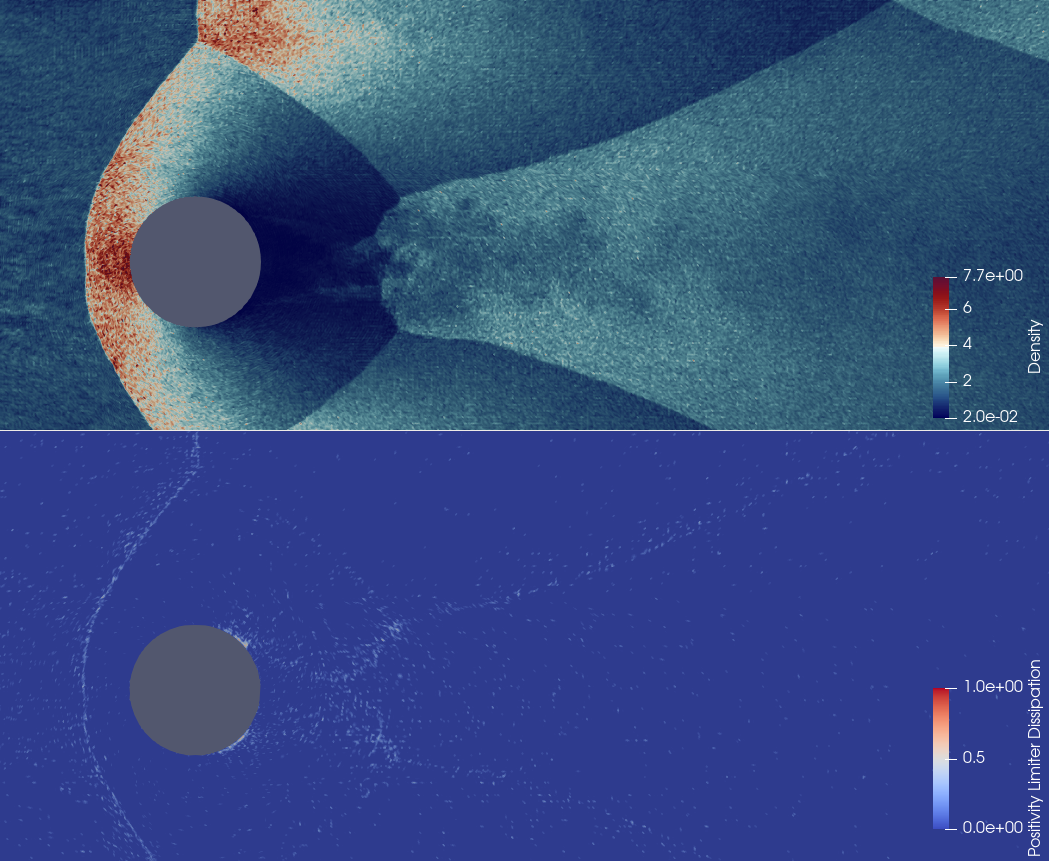} 
\centering
\caption{(top) Density plot of supersonic cylinder case at $t$ = 3.7 s, with positivity limiter. (bottom) Dissipation from positivity limiter, as a fraction of low-order flux blended into the high-order flux. }
\label{fig:cyl-positivity}
\end{figure}
Figure \ref{fig:cyl-positivity} shows the effect of the positivity limiter on the cylinder case. Normally, the simulation crashes almost instantly due to Gibbs phenomena causing negative densities, and this is solved by introducing the positivity limiter. However, with no diffusion to dissipate the noise caused by the strong density gradients, it propagates through the entire domain, giving the appearance of "static". This noise even pollutes the inlet region, which should physically be unaffected by features downstream of it. This noise destroys structures in the wake that should otherwise be visible - only the most basic features of the shocks are correctly captured. It is clear that positivity limiting is not enough on its own to bring out finer features of the flow.
\subsubsection{LPS in Channel Flow}
\begin{figure}
\includegraphics[width=0.8\linewidth]
{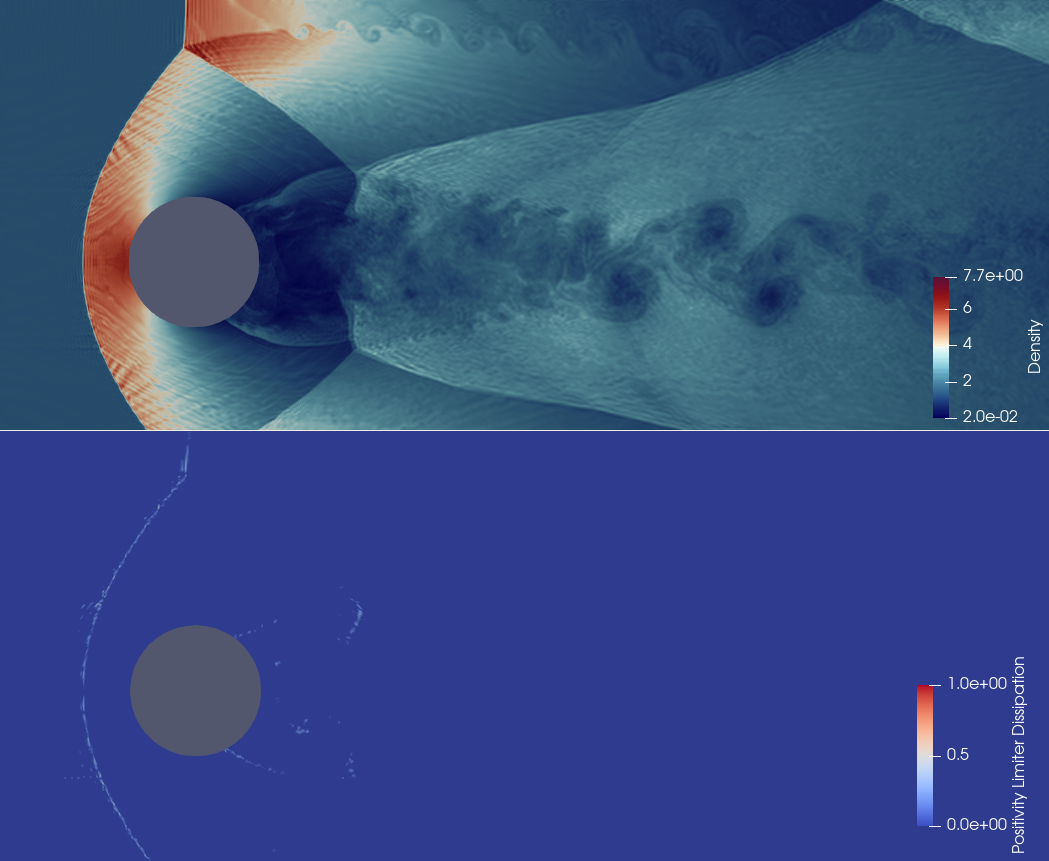} 
\centering
\caption{(top) Density plot of supersonic cylinder case at $t$ = 3.7 s, with positivity limiter and LPS. (bottom) Dissipation from positivity limiter, as a fraction of low-order flux blended into the final flux used.}
\label{fig:cyl-lps}
\end{figure}
Noting that the noise seen in Figure \ref{fig:cyl-positivity} consists of small pockets of high and low density, we enable LPS, as the technique is designed specifically for removing such high-frequency oscillations. It is clear from Figure \ref{fig:cyl-lps} that the technique removes a significant amount of noise. While some artifacts persist near the bow shock, and these are then advected into the rest of the domain, the "static" quality of the noise has disappeared, allowing much finer flow features to be seen. These include the Kelvin-Helmholtz instabilities at the density gradient near the top of the channel, and a better-defined wake.

\subsubsection{Restriction of Minmax Limiter using Ducros sensor}
\label{sec:minmax-restrict}
\begin{figure}
\includegraphics[width=0.8\linewidth]{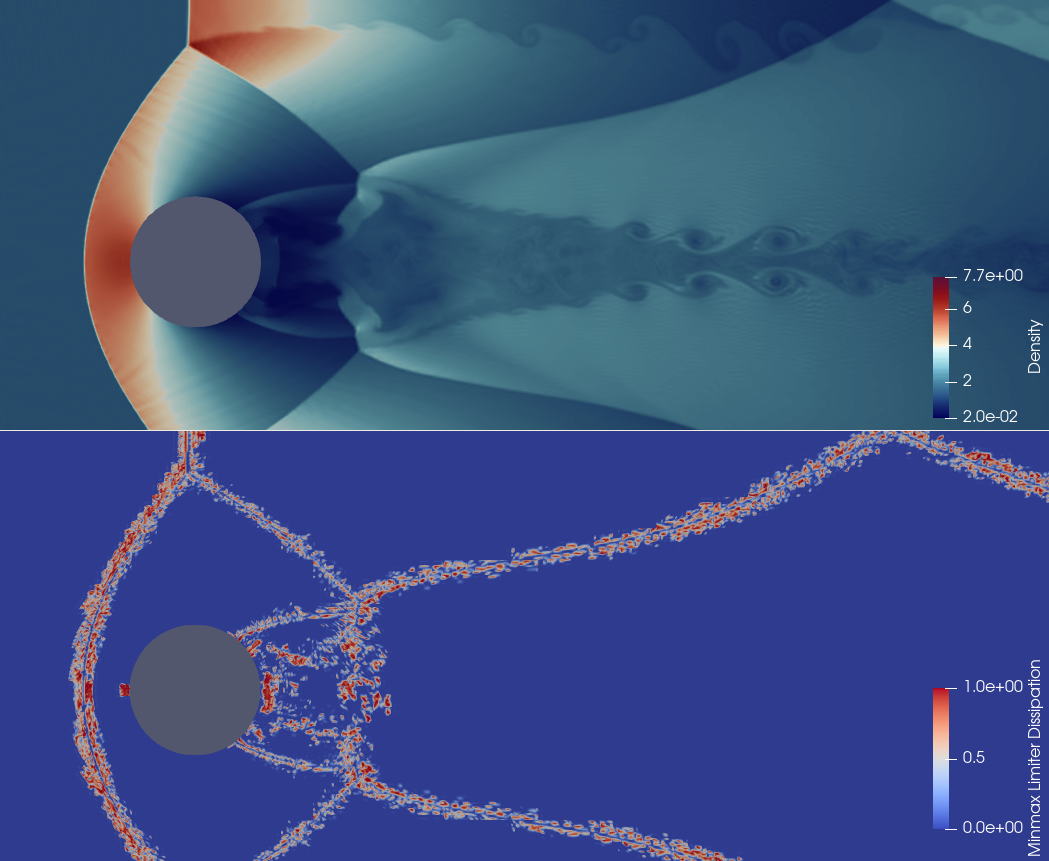}
\centering
\caption{(top) Density plot of the supersonic cylinder case at $t$ = 3.7 s, with minmax limiter restricted to regions of high Ducros sensor. LPS is also active. (bottom) Dissipation due to minmax limiter.}
\label{fig:cyl-ducros}
\end{figure}
To remove the remaining noise, we present a combination of a heuristic sensor (the Ducros sensor) with the minmax limiter in Figure \ref{fig:cyl-ducros}. The minmax limiter is enabled only within, or adjacent to, spectral elements where the Ducros sensor exceeds a given value $g$. Here we choose $g$ = 0.01, as the Ducros sensor only reaches significant values in a small region around the shocks. Thus a relatively low threshold is needed to damp the noise seen in the case with just the positivity limiter and LPS. The Ducros sensor restricts the dissipation only to very troublesome regions of the domain, around the main shocks, and thus prevents noise from travelling downstream. Together with LPS, this results in a very smooth solution, yet leaving small details well-resolved. These small features can form with the usual high-order method, seen in the wake before the transition to instability, and the Kelvin-Helmholtz instabilities near the walls of the channel.

\subsection{Supersonic Forward Facing Step}
\label{sec:forward-facing-step}
\begin{figure}
\includegraphics[width=0.8\linewidth]{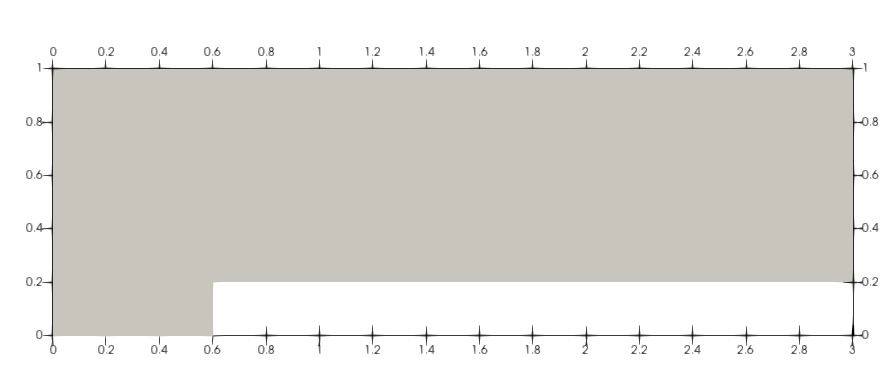}
\centering
\caption{Domain used in forward-facing step case. The element size $h$ is chosen so the corner of the step is at an element corner.}
\label{fig:ffs-domain}
\end{figure}

As mentioned in Section \ref{sec:Introduction}, the sharing of degrees of freedom (DoFs) between elements in CGSEM places each node near the centre of its corresponding subcell. To demonstrate this, we run a supersonic case with a forward-facing step, first described in \cite{WoodwardForwardFacingStep}. The domain is shown in Figure \ref{fig:ffs-domain}. We tessellate using square elements of length $h = \frac{1}{80}$ and order $p = 3$. We use the same initial and inlet conditions as the cylinder case, shown in (\ref{eq:channel_flow_conditions}), with only the geometry changing. If we set the blending coefficient $\alpha_{(j,k)} = 1.0$, both our CGSEM implementation and the corresponding DGSEM implementation are reduced to purely finite-volume simulations. The number of finite volumes is equal to the number of \textit{subcells} rather than the number of spectral elements.

\subsubsection{Comparison between CGSEM and DGSEM}

\begin{figure}
\includegraphics[width=0.8\linewidth]{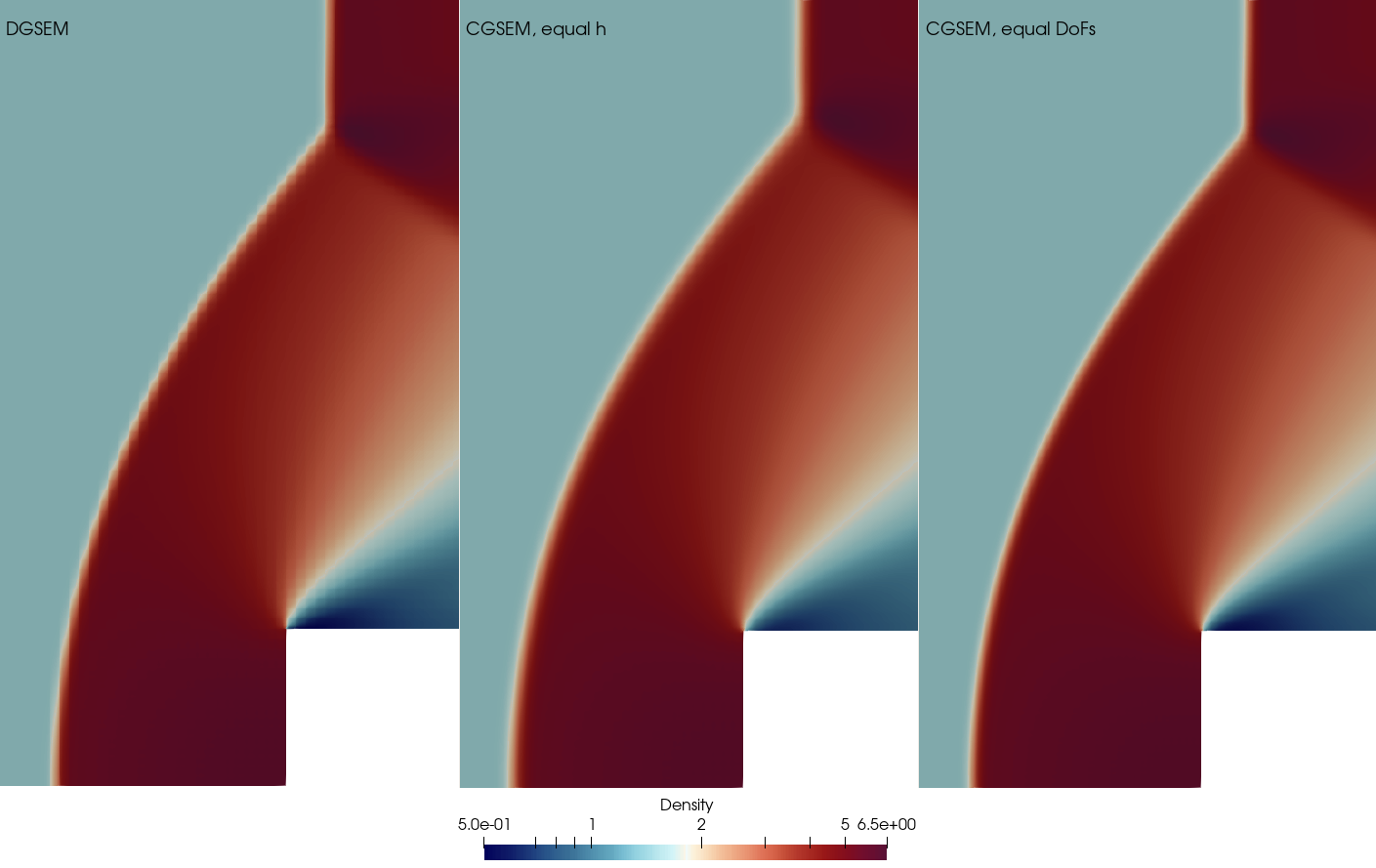}
\centering
\caption{Comparison of three forward-facing step cases on three different discretizations at $t$ = 4 s, computed with first-order finite volume methods. (left) DGSEM grid. (centre) CGSEM grid, with element size $h$ the same as for the DGSEM. (right) CGSEM grid, with the same number of degrees of freedom (DoFs) as the DGSEM. }
\label{fig:ffs-comparison}
\end{figure}

We run the DGSEM implementation in Trixi \cite{2025trixi}, a Julia-based CFD solver. In Figure \ref{fig:ffs-comparison}, we compare the DGSEM to two different CGSEM cases: one where $h$ is the same as for the DGSEM, and one where $h$ is refined so that the CGSEM case has roughly the same number of degrees of freedom (DoFs) as the DGSEM ($h = \frac{1}{105}$). We see that, while mesh imprinting is observable in all three cases, it is far less severe in the CGSEM cases, being least noticeable in the CGSEM case with equal DoFs. This is similar to the result seen in \cite{SonntagFFS}, Figure 5.3, where the author compared DGSEM subcells to equidistant nodes in a FV simulation. The DGSEM showed more severe mesh imprinting, as many nodes are located at faces of their subcells rather than near the centre. We also note that the CGSEM cases remain stable at higher timesteps than DGSEM. The maximum stable timestep for CGSEM (in the equal $h$ case) is $10^{-3}$ s vs. about $5\times10^{-4}$ s for DGSEM. This is in line with expectations, given our discussion from Section \ref{sec:Introduction} on CGSEM having larger minimum subcell size than DGSEM.
\subsection{Astrophysical Jet}
\label{sec:astro-jet}
Described in \cite{RUEDARAMIREZ2022} and in \cite{Astrojet2026}, the astrophysical jet case injects a high-density, fast-moving jet of monatomic gas into a region of lower density (on the domain [-0.375,0.375]²), initially at rest. We tessellate the 2D domain into 192 $\times$ 192 spectral elements, with order $p$ = 3. The inlet is chosen to be the y-interval $[-0.05, 0.05]$ on the left wall. The following initial conditions are imposed:

\begin{align}
    \rho_{0} = 0.5, \;\rho_{\mathrm{jet}} &= 5.0\nonumber\\ p_0 = 0.4127,\;\gamma&=1.66 \nonumber\\
    u_{\mathrm{jet},x} &= 800 \nonumber\\
    u_{\mathrm{jet},y} &= 0
\end{align}
The local Mach number within the jet is about 2000 and this, coupled with the high density gradients that result, makes limiting techniques necessary to preserve positivity.
\subsubsection{Positivity Limiter and LPS}
\begin{figure}
\includegraphics[width=0.8\linewidth]{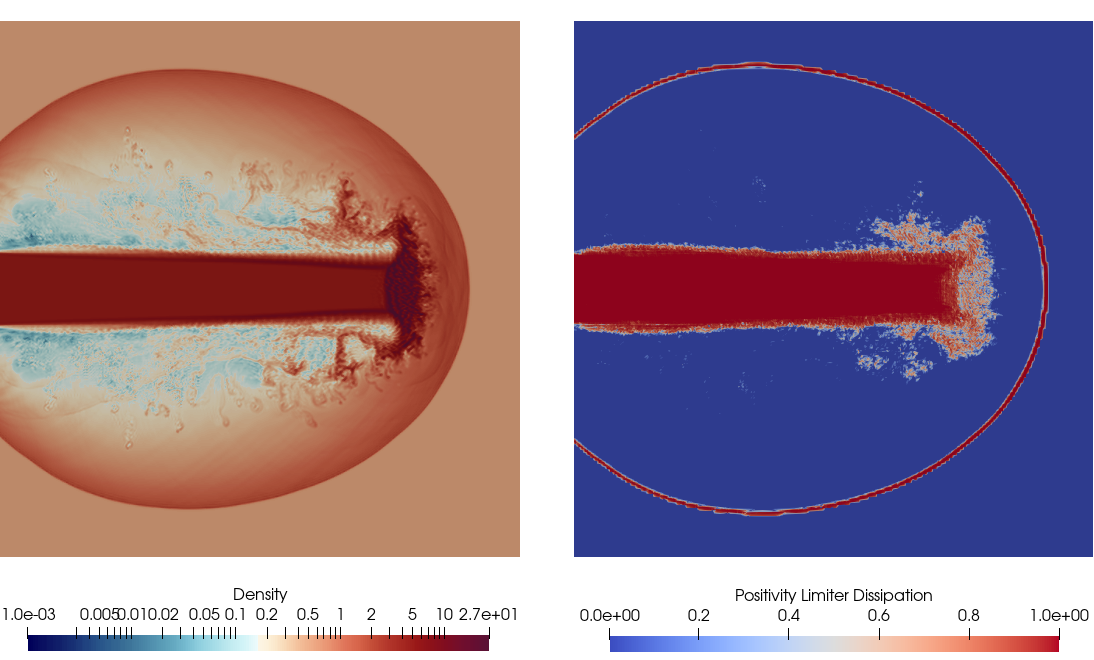}
\centering
\caption{Astrophysical jet case ($p$ = 3, 192 $\times$ 192 elements), at $t = 10^{-3}$ s, with positivity limiter and LPS active. Note artifacts within head of jet and at high density gradients.}
\label{fig:astr-lps}
\end{figure}

Figure \ref{fig:astr-lps} shows the astrophysical jet case with the positivity limiter and LPS applied. While LPS helped immensely in damping out such noise for the cylinder case, here we find it introduces artifacts, causing "waves" of density within the head of the jet and at density gradients. This is not observed in any of the other cases. We note that the LPS viscosity formula (\ref{eq:LPS_tau}) combined with a high Mach number results in relatively strong diffusion. However, this is matched by an equally high rate of advection, and so the timestep of about $4 \times 10^{-7} $s at a CFL of 0.8 should be sufficiently small. Reducing the CFL did not noticeably improve this result. Therefore the cause of the artifacts is not clear.
\subsubsection{Minmax Limiter}
As with the cylinder case, we find that the minmax limiter, restricted to regions where the Ducros sensor is significant, is sufficient to damp out ringing artifacts arising from the main "shock bubble" surrounding the jet. The gradient between the jet itself and the low density regions above and below it is also damped. We deactivate LPS due to the issues seen in Figure \ref{fig:astr-lps}. Notably, the Ducros sensor does not activate within the two "tails" above and below the head of the jet at the right, as the compressibility effects there are not significant enough. Hence these regions are not damped, and underresolved structures cause some mesh imprinting to be observed.

Within the "shock bubble" of the jet, we see that the limiter strongly damps ringing artifacts propagating inward from the bubble, as well as the features surrounding the jet. This results in a smooth case that looks very similar to that of \cite{RUEDARAMIREZ2022}. 
\begin{figure}
\includegraphics[width=0.8\linewidth]{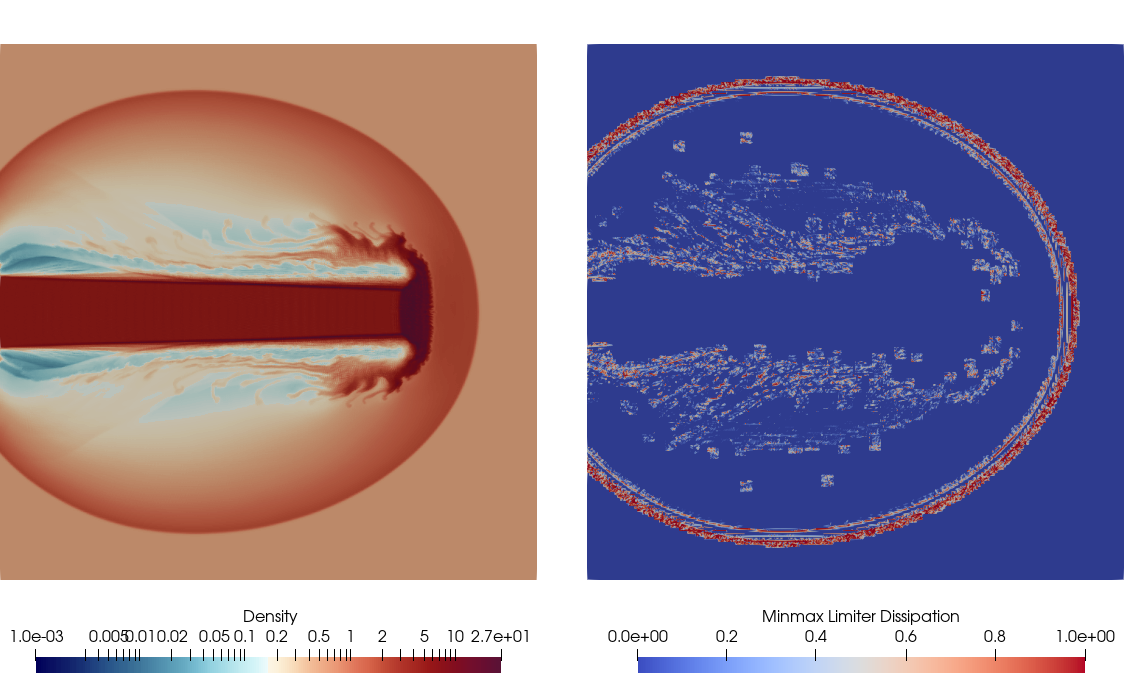}
\centering
\caption{Astrophysical jet case ($p$ = 3, 192 $\times$ 192 elements), at $t = 10^{-3}$ s, showing density (left) and dissipation from minmax limiting (right). The minmax limiter is restricted to areas of high Ducros sensor.}
\label{fig:astr-minmax}
\end{figure}
\subsection{Kelvin-Helmholtz instability}
\label{sec:khi-instability}
Described fully in \cite{RUEDARAMIREZ2022}, this case initially has two regions of gas of different densities, moving transversely past each other. Although this case is not supersonic, the regions move at high relative Mach, causing significant compressibility effects that require limiting to capture correctly. The instabilities at the boundary also give rise to structures that quickly create intricate details at smaller and smaller length scales, making them difficult to capture in low-order simulations. We tessellate the domain [-1,1]² using 64 $\times$ 64 quadrilateral elements with a polynomial order of $p$ = 7, and run the simulation from time $t = 0$ to $t = 10$. The initial conditions are:
\begin{align}
    \rho_{0}(x,y) &= \frac{1}{2}+\frac{3}{4}B \nonumber\\ p_{0}(x,y) &= 1\nonumber\\
    u_{x,0}(x,y) &= \frac{1}{2}(B-1) \nonumber\\
    u_{y,0}(x,y) &= \frac{1}{10}\sin(2\pi x)
\end{align}
where
\begin{equation}
B = \tanh{(15y + 7.5)} - \tanh{(15y-7.5)}
\end{equation}
We present two snapshots of the case -  one at $t$ = 3.4 s and one at $t$ = 10 s. This is to demonstrate the scheme's ability to resolve the small structures seen along the density gradients in the case, while allowing comparison with previous literature.
\begin{figure}
\includegraphics[width=0.8\linewidth]{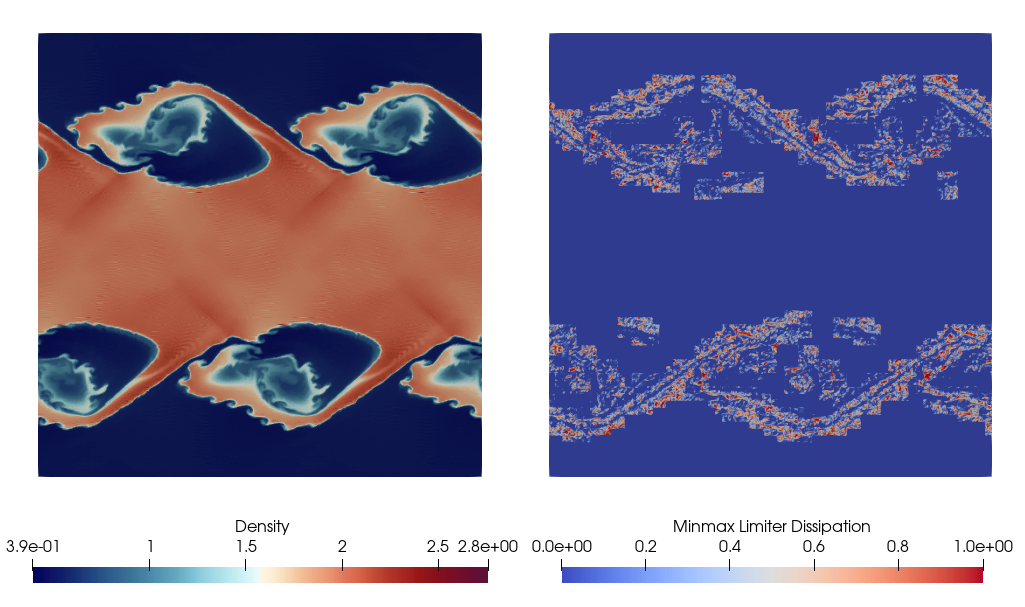}
\centering
\caption{Density plot of Kelvin-Helmholtz instability with minmax limiter, at 3.4 s. Note smaller instabilities forming along density interfaces.}
\label{fig:kh-instability-34}
\end{figure}
At $t$ = 3.4 s, the region of high-density gas has developed "branches" that extend out into the lower-density region, with each branch displaying its own smaller Kelvin-Helmholtz instabilities. The minmax limiter dissipates the region enough to maintain smoothness in both the high and low-density regions, producing a sharp, well-resolved gradient at the boundary between the two.

\begin{figure}
\includegraphics[width=0.8\linewidth]{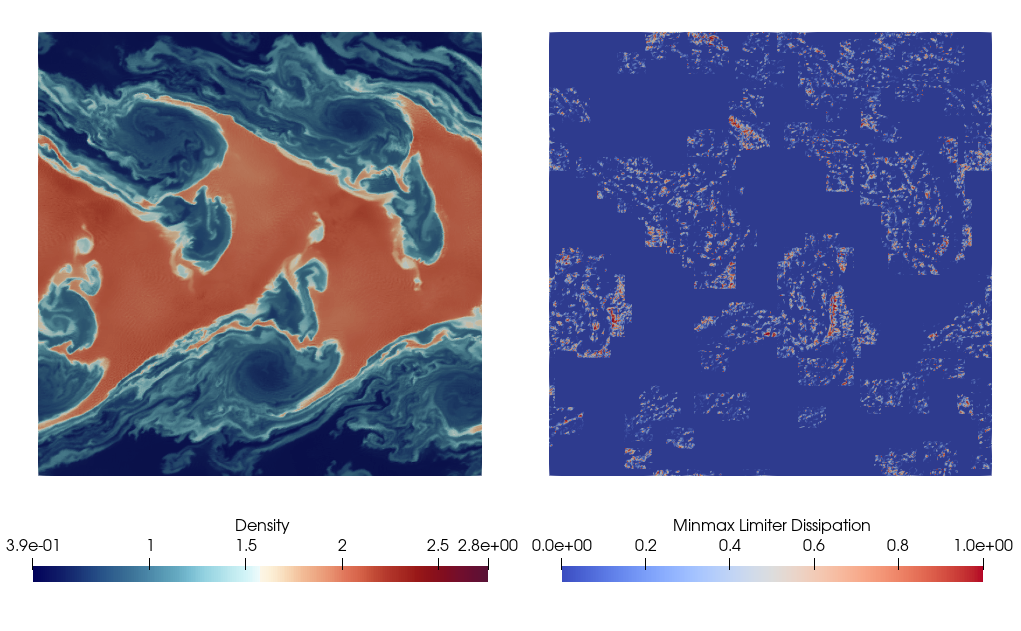}
\centering
\caption{(left) Density plot of Kelvin-Helmholtz instability with minmax limiter, at 10 s. (right) Dissipation from minmax limiter, restricted to regions of high Ducros.}
\label{fig:kh-instability-10}
\end{figure}
By the end of the simulation, there has been significant mixing of the two regions of gas, such that high density gradients are ubiquitious. However, the simulation remains well-resolved, with minimal ringing artifacts. At both times, the major features of the solution match those seen in \cite{RUEDARAMIREZ2022}.
\subsection{Viscous Flow over an Airfoil}
\label{sec:airfoil}
To show the scheme's effectiveness in simulations of the full Navier-Stokes equations, we study the transonic viscous flow over a 2D slice of the ONERA OAT15A airfoil, with a mesh developed for SOD2D in \cite{Limonchi2027OAT15A} (800,000 nodes with order $p = 3$). The diffusive term is discretized according to the usual calculations of gradients and stress tensor in SOD2D \cite{sod2dOrigPaper}, based on the model presented by Toro \cite{ToroRiemannSolvers}, without flux differencing formulae or limiting techniques. The domain is large enough that boundary effects do not affect the flow near the airfoil throughout the simulation time $t_f = 15 $ s. This time is enough for the system to establish an oscillating "steady state", with instabilities at the shock. A no-slip condition is imposed at the surface of the airfoil. We use the following parameters:

\begin{align*}
    \mathrm{Ma}_{\infty} &= 0.73 \\
    \mathrm{Re} &= 3\times10^6 \\
    \alpha &= 3.5^{\circ} \\
    \gamma &= 1.4
\end{align*}
where $\alpha$ is the angle of attack. We set the polynomial order $p = 3$ on a domain of 800,000 nodes.

Although the freestream Mach number is subsonic, the geometry is such that the local velocity exceeds Mach 1 near the surface of the airfoil, and a shock forms.

\begin{figure}
\includegraphics[width=\linewidth]{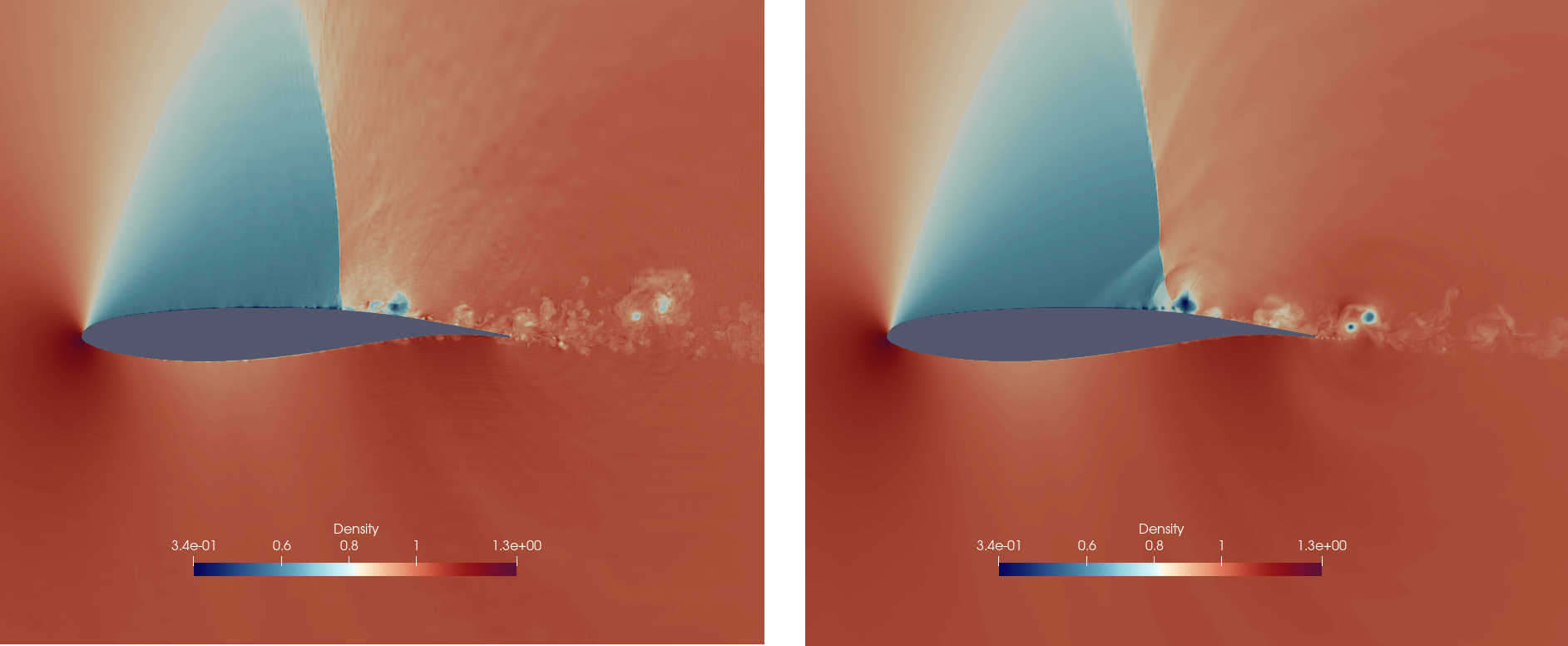}
\centering
\caption{Density plot of shock-boundary layer interaction over an airfoil, at $t$ = 15 s, without LPS (left) and with LPS (right). Positivity limiter is enabled and minmax limiter is restricted to regions of high Ducros sensor.}
\label{fig:buffeting-no-lps}
\end{figure}

\begin{figure}
\includegraphics[width=0.8\linewidth]{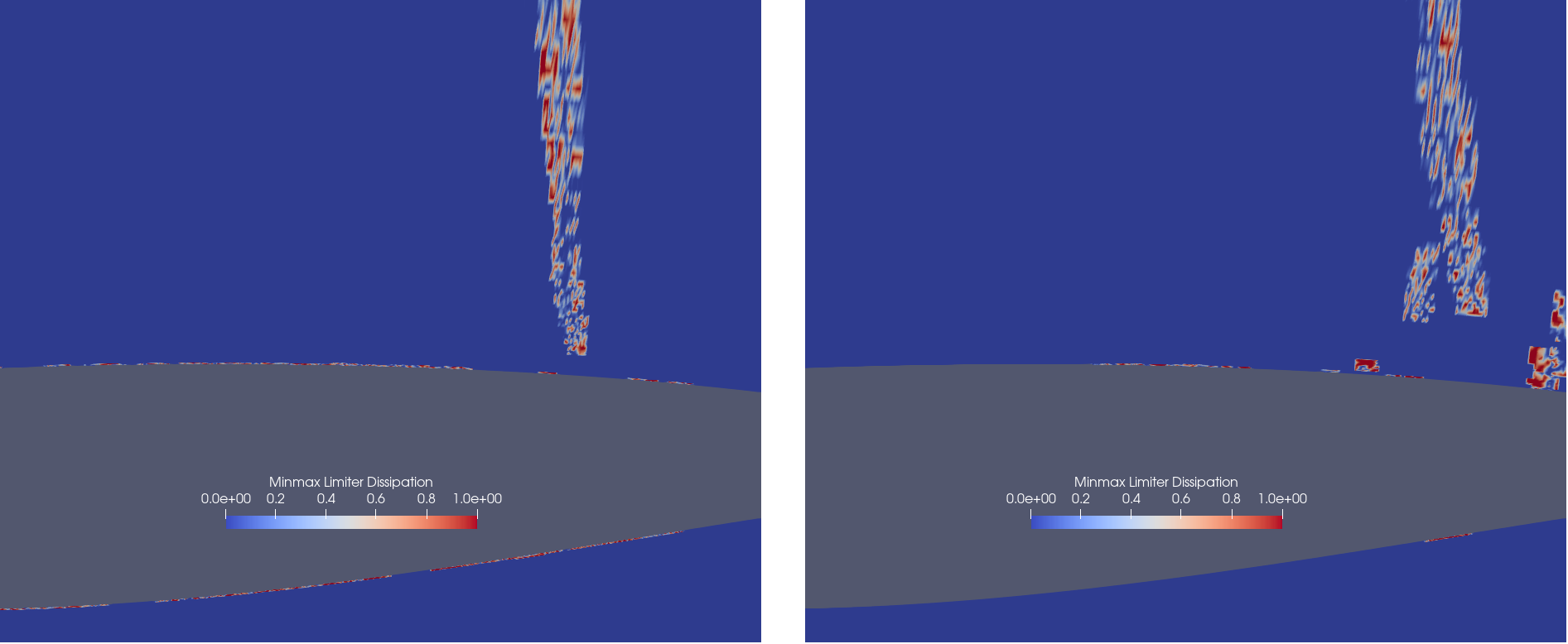}
\centering
\caption{Closeup of minmax limiter dissipation for the airfoil case at $t = 15$ s, without LPS (left) and with LPS (right).}
\label{fig:buffeting-minmax}
\end{figure}

In Figure \ref{fig:buffeting-no-lps}, we present the case with the positivity limiter and minmax limiter (restricted to regions of high Ducros sensor). The density gradients of the case appear to be weaker than in the other cases we have presented, and as a result the Ducros sensor is not high enough to trigger limiting in most of the domain (see Figure \ref{fig:buffeting-minmax}). It triggers in small regions along the shocks, and very close to the surface of the airfoil. As a result, significant noise propagates through the domain, obfuscating features such as the vortices at the trailing edge and the region directly behind the shock.

Running the case with LPS, we find that it is sufficient to damp the unphysical artifacts, resulting in a much cleaner solution. The high-order stabilization also significantly reduces the activation of the combined Ducros/minmax limiter along the surface of the airfoil, as shown in Figure \ref{fig:buffeting-minmax}. Notably, LPS causes the position of the shock to move backwards slightly - this is likely due to the stabilization preventing flow detachment earlier along the chord.

\section{Conclusions} \label{sec:Conclusions}
We have demonstrated that it is possible to re-write the advective term of the CGSEM as a flux-differencing formula, based on the SBP property of the CGSEM operators. Writing in this form and using metric dealiasing makes it clear that the method is locally conservative. Using different two-point fluxes, we can efficiently make the scheme equivalent to any split-form, allowing for the inclusion of desirable properties such as conservation of kinetic energy or entropy. 

The $h$-convergence test, using the method of manufactured solutions, shows that the scheme exhibits the expected convergence properties. For odd-numbered polynomial orders $p$, an order of convergence of $p+1$ is achieved. For even numbers, LPS is required to improve the order from $p$ to $p+1$.

We show that blending fluxes of low-order methods into this high-order formula can minimise stability issues caused by shockwaves and under-resolved small-scale structures. These improvements are made possible through the use of both monolithic convex limiters, and heuristic sensors which can detect a-priori where limiting will be needed. Depending on the desired outcome, the limiting techniques can be chosen to improve the quality of the solution through dissipating numerical noise, or making the method provably positivity-preserving. The guaranteed positivity of density and pressure allows the robust simulation of very challenging cases taken from the literature, such as the astrophysical jet, which has a high Mach number.
While it efficiently removes ringing artifacts, the method still accurately resolves high gradients, such as the main bow shock of the channel flow around the cylinder and the boundary between regions of different densities in the Kelvin-Helmholtz instability.
Lastly, we have shown that it is possible to extend the method to include additional stabilization terms, as we incorporate LPS while preserving positivity of density and pressure for the compressible Euler equations. We also demonstrated, using the airfoil case, that the limited advective term can work alongside physical diffusive terms that are calculated without limiting. Despite the need for the solution to be continuous at every point of the domain, the results show that with suitable limiting techniques, it is still possible to efficiently and cleanly capture shocks. To the best of our knowledge, this is the first time that the subcell limiting approach based on flux differencing and SBP operators has been demonstrated to work with a CGSEM discretization.
\section*{Declaration of competing interest}
The authors declare that they have no known competing financial
interests or personal relationships that could have appeared to influence
the work reported in this paper.

\section*{Declaration of usage of artificial intelligence tools}
During the preparation of this work, the authors used Claude Opus 5.5 for flagging minor typos and errors in the writing of the paper. After using this tool, the authors reviewed and edited the output as needed and take full responsibility for the content of the published article.

\section*{Data availability and reproducibility}
The settings and version of SOD2D used for each simulation may be found in the reproducibility repository at \url{https://github.com/mcdc64/2026-subcell-limiting-cgsem}, or on request. 

\section*{Acknowledgments}

All authors gratefully acknowledge funding from the European Research Council through the Synergy Grant Agreement No. 101167322-TRANSDIFFUSE.

Andrés M. Rueda-Ramírez gratefully acknowledges funding from the Spanish Ministry of Science, Innovation, and Universities through the ``Beatriz Galindo'' grant BG23-00062.

\printcredits

\bibliographystyle{model1-num-names}
%\bibliographystyle{cas-model2-names}

\bibliography{Biblio.bib}

\section*{Appendices}
\appendix

\section{Extension to 2D and 3D Discretizations on Unstructured Curvilinear Meshes} \label{app:3D}

\subsection{Adjustments to Flux-Differencing Formulae}
The flux differencing method extends logically to 2D and 3D meshes defined by tensor products of 1D meshes. For brevity, we will look at the 3D case, from which the 2D case readily follows.

In tensor product meshes, the staggered fluxes can be evaluated independently along each reference direction within an element. However, care must be taken when considering nodes that belong to multiple elements. Unlike the 1D case, the possibly unstructured nature of the mesh means that a natural choice of element directly to the "left" or "right" of the current element is no longer guaranteed. Hence, the flux differencing formula (\ref{eq:fluxdiff}) must be adjusted. Letting $n$ be a "global" index of a node, we explicitly sum over the set of all elements $E_n$ containing that node. The flux contributions at node $n$ from $E_n$ are written: 
\begin{align}
m_{n} \dot{\state{u}}_{n} =
\sum_{e\in E_n}\Big(
 & \delta_{0i^e_n}'\stateG{\Gamma}^{e}_{(i^e_n-1,i^e_n)j^e_nk^e_n}
- \delta_{Ni^e_n}'\stateG{\Gamma}^{e}_{(i^e_n,i^e_n+1)j^e_nk^e_n} \nonumber \\
+& \delta_{0j^e_n}'\stateG{\Gamma}^{e}_{i^e_n(j^e_n-1,j^e_n)k^e_n}
- \delta_{Nj^e_n}'\stateG{\Gamma}^{e}_{i^e_n(j^e_n,j^e_n+1)k^e_n} \nonumber \\
+& \delta_{0k^e_n}'\stateG{\Gamma}^{e}_{i^e_nj^e_n(k^e_n-1,k^e_n)}
- \delta_{Nk^e_n}'\stateG{\Gamma}^{e}_{i^e_nj^e_n(k^e_n,k^e_n+1)} \Big) 
\end{align}
where\begin{equation}
    \delta_{jk}' = 1 - \delta_{jk} 
\end{equation}
and
\begin{equation}
    m_n = \sum_{e\in E_n} J^e \omega_{i^e_n }\omega_{j^e_n} \omega_{k^e_n}
\end{equation}
with $i^e_n$, $j^e_n$, and $k^e_n$ being the local indices associated to node $n$ within each element, in the reference directions $\xi$, $\eta$, and $\zeta$.
The "exclusive Kronecker delta" is used to exclude fluxes evaluated between different elements, as the "next" node along a line in a particular reference direction is no longer well defined. By summing over $E_n$, the correct result is obtained for the node $n$.

\subsection{Limiting Techniques}
The limiting techniques discussed in Section \ref{sec:bounds} also work according to the same logic as in the 1D case.
Increasing the number of dimensions means that monolithic convex limiting requires more bar states to be taken into account, as well as the magnitude of the normal vectors between the subcells. Specifically, \textit{all} bar states between a node $n$ and its connected nodes must be included in the convex combinations shown in (\ref{eq:convex_combo_pos}). Here we take "connected" to mean that the subcells of the nodes share a face. Letting $C(j)$ be the set of indices of nodes connected to node $j$, \eqref{eq:convex_combo_pos} becomes (on a possibly unstructured mesh)
\begin{equation}\label{eq:convex_combo_pos_3d}
    \state{u}_{j}^{n+1} = \bigg(1-\frac{\Delta t}{m_j}\sum_{k\in C(j)}\lambda_{(j,k)}|\mathbf{n}_{(j,k)}|\bigg)\state{u}_{j}^{n} + \frac{\Delta t}{m_j}\sum_{k\in C(j)}\lambda_{(j,k)}|\mathbf{n}_{(j,k)}|\bar{\state{u}}_{(j,k)}
\end{equation}
This changes the CFL condition described in  (\ref{eq:cfl_convex}):
\begin{equation}\label{eq:cfl_convex_3d}
    \frac{\Delta t}{m_j}\sum_{k\in C(j)}\lambda_{(j,k)}|\mathbf{n}_{(j,k)}|<1
\end{equation} 
where $\lambda_{(j,k)}$ is an upper bound for the maximum wave speed of the Riemann problem for the states at nodes $j$ and $k$, and $\mathbf{n}_{(j,k)}$ is the normal vector from \eqref{eq:lowOrderNormal}. In 1D the normal can be ignored for the convex combination, as it is always of magnitude 1. In multiple dimensions, its inclusion in the convex coefficients follows directly from the definition of the low-order flux. This inclusion was shown by Guermond and Popov in \cite{Guermond2016Invariant} (section 3.3) to be sufficient for the scheme to preserve convex invariants. The conditions for the positivity and minmax limiters given in \eqref{eq:positivity-limiter-condition} and \eqref{eq:minmax-limiter-condition} change similarly, multiplying each instance of $\lambda_{(j,k)}$ by $|\mathbf{n}_{(j,k)}|$.

(\ref{eq:cfl_convex_3d}) imposes a strict limitation on the timestep for cases in 2D and 3D. Instead of each subcell being connected to 2 neighbors, it is instead connected to 6 neighbours on a structured mesh in 3D, or arbitrarily many on an unstructured mesh.

%Author biography without author photo.
%Author biography. Author biography. Author biography.
%Author biography. Author biography. Author biography.
%Author biography. Author biography. Author biography.
%Author biography. Author biography. Author biography.
%Author biography. Author biography. Author biography.
%Author biography. Author biography. Author biography.
%Author biography. Author biography. Author biography.
%Author biography. Author biography. Author biography.
%Author biography. Author biography. Author biography.
%\bio{figs/pic1}
%Author biography with author photo.
%Author biography. Author biography. Author biography.
%Author biography. Author biography. Author biography.
%Author biography. Author biography. Author biography.
%Author biography. Author biography. Author biography.
%Author biography. Author biography. Author biography.
%Author biography. Author biography. Author biography.
%Author biography. Author biography. Author biography.
%Author biography. Author biography. Author biography.
%Author biography. Author biography. Author biography.
%\bio{figs/pic1}
%Author biography with author photo.
%Author biography. Author biography. Author biography.LPS
%Author biography. Author biography. Author biography.
%Author biography. Author biography. Author biography.
%Author biography. Author biography. Author biography.

\end{document}